\documentclass[11pt,reqno]{amsart}
\usepackage[T1]{fontenc}
\usepackage{lmodern}
\usepackage{amsmath,amssymb,mathtools}
\usepackage[margin=1.15in]{geometry}
\usepackage{booktabs}
\usepackage[hidelinks]{hyperref}
\hypersetup{pdfauthor={Daniel Rubin},pdftitle={Critical Gaussian Moments of Random Cyclotomic Module Lattices}}
\usepackage{microtype}
\newtheorem{theorem}{Theorem}[section]
\newtheorem{lemma}[theorem]{Lemma}
\newtheorem{proposition}[theorem]{Proposition}
\newtheorem{corollary}[theorem]{Corollary}
\newtheorem{conjecture}[theorem]{Conjecture}
\theoremstyle{remark}\newtheorem{remark}[theorem]{Remark}
\newcommand{\OO}{\mathcal O}
\newcommand{\EE}{\mathbb E}
\newcommand{\PP}{\mathbb P}
\newcommand{\RR}{\mathbb R}
\newcommand{\ZZ}{\mathbb Z}
\newcommand{\QQ}{\mathbb Q}
\newcommand{\FF}{\mathbb F}

\newcommand{\cH}{\mathcal H}
\newcommand{\norm}[1]{\lVert#1\rVert}
\newcommand{\abs}[1]{\lvert#1\rvert}
\newcommand{\gq}[2]{\genfrac{[}{]}{0pt}{}{#1}{#2}_{Q}}
\DeclareMathOperator{\Var}{Var}
\DeclareMathOperator{\rank}{rank}
\DeclareMathOperator{\Tr}{Tr}
\DeclareMathOperator{\sat}{sat}
\title[Critical Gaussian moments of cyclotomic module lattices]{Critical Gaussian Moments of Random Cyclotomic Module Lattices}

\author{Daniel Rubin}
\address{Basis Labs}
\email{dan@basis-zk.com}
\date{December 4, 2026}
\begin{document}
\begin{abstract}
We study determinant-one cyclotomic module lattices obtained by lifting independent uniform local codes modulo an odd rational prime. For fixed module rank $t\ge3$ we prove mean-square Gaussian concentration around an explicit sum of the primal and dual kernel contributions for every modulus tending to infinity, and determine the sharp polylogarithmic transition to Gaussian universality. At rank two we prove concentration in probability and, for prime moduli $q\asymp n^A$ with fixed $A>176/25$ and field degree $n$, evaluate the complete critical second moment: at width $s=e^{c/(2n)}$ the mean tends to $1+e^c$ and the second moment to $1+4e^c+e^{2c}$. The entire limiting variance $2e^c$ is carried by two explicit coordinate codes of combined probability asymptotic to $2q^{-n}$; deleting them restores mean-square concentration. For arbitrary fixed $t\ge2$ and sufficiently large fixed $A$ we prove that the Gaussian weight of full-rank ordered $t$-tuples has mean tending to $e^{tc}$ at $s=e^{c/(tn)}$. The proofs combine positive finite-field moment decompositions, uniform arithmetic height estimates, stable-lattice Gaussian bounds, determinant-fiber integration, and quantitative Hecke spectral averaging. The intermediate-rank terms of the higher critical moments remain open.
\end{abstract}
\maketitle

\section{Introduction}
\label{sec:intro}
The extent to which arithmetic lattices share the geometry of random Euclidean lattices depends on both the sampling measure and the observable. Continuous mean-value formulas, beginning with Siegel and Rogers \cite{Siegel,Rogers}, provide one way to study this question. Recent arithmetic versions give moment formulas for module lattices over number fields \cite{GSV,GSVVshort}, and related work treats random ideal lattices \cite{GVideal}. Finite ensembles obtained from codes are especially natural in coding theory and in the study of module lattices. Classical Construction A averaging goes back to Loeliger \cite{Loeliger}, with product-code constructions developed, for example, in \cite{HuangNarayanan}. A discrete arithmetic Rogers formula is established in \cite{GSVVfixed}.

The simultaneous limit in which the number-field degree grows and the rational modulus grows slowly is distinct from the fixed-field, large-prime-ideal-norm limit. A rational prime may split into many factors, and its residue-field cardinality alone does not describe the Euclidean normalization of a full-modulus lift. Moreover, finite lifts contain short deterministic sublattices in both the primal and the dual. These sublattices can prevent universality for one observable while leaving another observable asymptotically unaffected. Our aim is to determine both the scale of Gaussian universality and the arithmetic source of exceptional moments at the critical order, where equidistribution alone cannot control rare cusp configurations.

\subsection{Ensemble and main result}
Let $n=2^j\to\infty$, $K=K_n=\QQ(\zeta_{2n})$, and $\OO=\ZZ[\zeta_{2n}]$. Equip $K\otimes_\QQ\RR$ with the Euclidean pairing
\begin{equation}\label{eq:metric}
 \langle x,y\rangle=n^{-1}\Tr_{K/\QQ}(x\overline y),
\end{equation}
extended to the real algebra; on $K^t$ use the orthogonal product metric. In this normalization the power basis of $\OO$ is orthonormal. Fix $t\ge2$, $1\le r<t$, and set
\[
 N=tn,\qquad R=r/t,\qquad a=q^{-(1-R)}.
\]
For an odd rational prime $q$, write $q\OO=\prod_{i=1}^g\mathfrak p_i$, with $Q_i=\abs{\OO/\mathfrak p_i}=q^{f_i}$. Choose $C_i\subseteq\FF_{Q_i}^t$ independently and uniformly among the $r$-dimensional subspaces. Define
\begin{equation}\label{eq:ensemble}
 \Gamma_C=\{x\in\OO^t:x\bmod\mathfrak p_i\in C_i\ \forall i\},\qquad L_C=a\Gamma_C.
\end{equation}
This is a determinant-one lattice. We refer to this distribution as the full-modulus ensemble.

For a Euclidean lattice $L$ and $s>0$, write
\[
 Z_L(s)=\sum_{x\in L}e^{-\pi\norm{x}^2/s^2},\qquad
 \vartheta(x)=\sum_{k\in\ZZ}e^{-\pi x^2 k^2}.
\]
The function $Z_L(s)$, commonly called the Gaussian mass of $L$, is the restriction of the classical lattice theta function to the imaginary axis, with the width parametrization $\tau=i/s^2$. It is the discrete counterpart of the Gaussian integral over Euclidean space. For a determinant-one lattice ensemble, the natural statistical prediction is $Z_L(s)\approx 1+s^N$, where the first term is the contribution of the origin and the second is the continuous Gaussian integral. We refer to convergence to this prediction at the critical width $s=e^{c/N}$ as Gaussian-mass universality.

The primal and dual deterministic kernels are $q^R\OO^t\subseteq L_C$ and $q^{1-R}\OO^t\subseteq L_C^*$. Put
\begin{equation}\label{eq:kernels}
 P_n(s)=\vartheta(q^R/s)^N,\quad D_n(s)=\vartheta(q^{1-R}s)^N,
 \quad M_n(s)=P_n(s)+s^N D_n(s).
\end{equation}

\begin{theorem}[Two-kernel concentration]\label{thm:main}
Fix $t\ge3$ and $1\le r<t$. Let $q=q_n$ be any sequence of odd rational primes tending to infinity. For $s=e^{c/N}$,
\begin{equation}\label{eq:main}
 \EE_C\bigl(Z_{L_C}(s)-M_n(s)\bigr)^2=o(1),
\end{equation}
uniformly for $c$ in compact real intervals and without a restriction on the splitting type of $q$. If additionally $q\le\sqrt n$, then, writing $f=\operatorname{ord}_{2n}(q)$, there exists $\kappa_0>0$ depending only on $t,r$ and a bound on $\abs{c}$, such that for all sufficiently large $n$ along the sequence,
\begin{equation}\label{eq:rate}
 \EE_C\bigl(Z_{L_C}(s)-M_n(s)\bigr)^2
 \le \exp\bigl(-\kappa_0\min\{n,f\log q\}\bigr).
\end{equation}
\end{theorem}

The two terms of $M_n$ arise from different representations of Gaussian mass. The first is the contribution of the primal kernel; the second is the contribution of the dual kernel after Poisson summation. These are not disjoint subsets of a single primal Gaussian sum. The assertion is an additive approximation in absolute mean square, even when $M_n$ is unbounded.

\begin{corollary}[Critical modulus]\label{cor:critical}
Under the assumptions of Theorem~\ref{thm:main}, put $\mu=\min\{R,1-R\}$ and $x_n=\pi q^{2\mu}-\log N$. For fixed $c$,
\[
 Z_{L_C}(e^{c/N})\xrightarrow{L^2}1+e^c
 \quad\Longleftrightarrow\quad x_n\to+\infty.
\]
The equivalence also holds with convergence in probability in place of $L^2$ convergence. If $x_n\to x\in\RR$, and $F(x)=\exp(2e^{-x})$, the $L^2$ limit is
\begin{equation}\label{eq:window}
 \begin{cases}
 F(x)+e^c,& R<1/2,\\
 (1+e^c)F(x),&R=1/2,\\
 1+e^cF(x),&R>1/2.
 \end{cases}
\end{equation}
If $x_n\to-\infty$, then $M_n(e^{c/N})\to\infty$ and \eqref{eq:main} still holds. In particular the threshold scale is $(\log N/\pi)^{1/(2\mu)}$.
\end{corollary}

\subsection{Critical moments and the full-span theorem}
The rank restriction in Theorem~\ref{thm:main} is substantive. At $t=2$ even above the critical modulus rare codes prevent mean-square universality. We prove relative $L^1$ concentration for every $q\to\infty$ and the same critical-window transition in probability (Theorem~\ref{thm:rankoneconcentration} and Corollary~\ref{cor:rankwindow}). For polynomial moduli we obtain the complete second moment.

\begin{theorem}[Exceptional critical moment; see Theorem~\ref{thm:complete}]\label{thm:introcomplete}
Let $t=2$, $r=1$, and $q\asymp n^A$ be odd primes with a fixed $A>176/25$. At $s=e^{c/(2n)}$,
\[
 \EE Z_L(s)\longrightarrow1+e^c,\qquad
 \EE Z_L(s)^2\longrightarrow1+4e^c+e^{2c},\qquad
 \Var Z_L(s)\longrightarrow2e^c.
\]
The two individual codes $\mathcal E_1,\mathcal E_2$ selecting the same coordinate line at every residue factor have probabilities asymptotic to $q^{-n}$ each. Each contributes $e^c+o(1)$ to the centered second moment; on their complement the centered second moment tends to zero.
\end{theorem}
In particular, at $s=1$, the mean tends to two and the second moment to six, rather than four. The mass on either exceptional code is asymptotic to $q^{n/2}$; their vanishing probabilities do not eliminate their contribution at order two. Removing them restores mean-square convergence. A uniform systematic graph distribution retains one of the two codes, whereas the invertible graph distribution retains neither (Corollary~\ref{cor:conditioned}). This distinguishes ensembles that agree with probability tending to one but differ in an unbounded moment. It also illustrates that the limits of fixed field and growing modulus and of growing field with polynomial modulus are different: at fixed $K$, the second moment diverges as $q\to\infty$ (Proposition~\ref{prop:fixedfield}).

For any fixed $t\ge2$, write $F_t(L,s)$ for the Gaussian weight of ordered $t$-tuples of vectors of full arithmetic rank (independent over $K$ before scalar normalization). Define the sufficient exponent
\[
 A_t=\begin{cases}176/25,&t=2,\\(4t^2-t-3)/2,&t\ge3.\end{cases}
\]
\begin{theorem}[Full-span asymptotic, Theorem~\ref{thm:fullspan}]\label{thm:introfull}
Fix $t\ge2$, $1\le r<t$, and $q\asymp n^A$ for a fixed $A>A_t$. Then at $s=e^{c/(tn)}$,
\[
 \EE_C F_t(L_C,s)=e^{tc}+o(1),
\]
with no splitting restriction and uniformly for bounded $c$.
\end{theorem}
The proof starts with an exact Haar formula for the nonsingular statistic on $\mathrm{SL}_t(K\otimes\RR)/\mathrm{SL}_t(\OO)$. Since the determinant is invariant under the group, this integral is not an ordinary independent-column Rogers integral. With $g_{n,t,s}$ the continuous Gaussian determinant density, we prove
\[
 \int F_t(L,s)\,d\mu(L)=\frac{s^{t^2n}}{\prod_{j=2}^t\zeta_K(j)}
 \sum_{\delta\in\OO\setminus\{0\}}g_{n,t,s}(\delta)
 \sum_{\mathfrak a_1\cdots\mathfrak a_{t-1}\mid(\delta)}
 \prod_{j=1}^{t-1}(N\mathfrak a_j)^{-j}.
\]
We evaluate this arithmetic sampling formula in growing degree, obtaining $e^{tc}+o(1)$ independently of the finite modulus (Theorems~\ref{thm:haarexact} and \ref{thm:haarfull}). The boundedness of the nonsingular Gaussian statistic in the cusps permits quantitative spectral transfer to the original unsmoothed finite ensemble. At $t=2$, the separate rank-one analysis completes the second moment. At $t\ge3$, the full-span theorem does not determine intermediate-rank contributions to the $t$th moment; we state the remaining conjecture in Section~\ref{sec:future}. The polynomial exponents above are conservative, not sharp.

\subsection{Relation to previous work and the broader program}
The arithmetic mean-value formulas of Kim \cite{KimRogers}, Hughes \cite{Hughes}, and Alam--Str\"ombergsson \cite{AlamStrombergsson} extend the Siegel--Rogers framework over number fields. Gargava, Serban and Viazovska \cite{GSV}, and Gargava, Serban, Viazovska and Viglino \cite{GSVVshort}, study growing-degree families with fixed module rank and obtain quantitative moment estimates for lattice-point counts in bounded sets. Their geometric setting is closely related, but the observable here is Gaussian and the critical order equals the module rank. The critical full Haar moment is divergent; subcritical formulas, where the number of independent columns is strictly below the module rank, do not determine it. The closest discrete comparison (developed from the earlier preprint \cite{GSVVeffective}) is \cite[Theorem 42]{GSVVfixed}, an approximate Rogers formula for code-lifted modules in a prime-ideal limit. Its subcritical order and rank-drop estimates do not cover nonsingular critical tuples: every such contributing integral matrix drops rank at the primes above the modulus. Our theorems are simultaneous limits, with degree and rational modulus growing together, and are not direct improvements of the module-rank thresholds in the sharp ball-counting results of \cite{GSVVshort}.

The use of Hecke correspondences to relate discrete arithmetic ensembles to continuous invariant measures is classical, notably \cite{COU}. The connection to arithmetic Rogers formulas is explicitly discussed in \cite[Remark 43]{GSVVfixed}, where controlling noncompactly supported observables is identified as a difficulty. De Boer, Page, Toma and Wesolowski \cite{dBPTW} develop quantitative Hecke equidistribution for module lattices over varying number fields, with explicit treatment of determinant characters. Their methods are close to the spectral component of our work. We use a single prescribed rational-modulus correspondence on a fixed determinant-one component, and exploit the fact that its composition with the adjoint is a genuine special-linear spherical operator. Known bounds of Blomer--Brumley \cite{BB} and Oh \cite{Oh} give the requisite local contraction; we do not claim a new spectral gap. The new observable-specific step is to separate the divergent singular sector from the nonsingular sector before applying equidistribution, and to control the latter uniformly in the degree. Determinant-fiber counting has precedents in dimension-two moment formulas with congruence conditions \cite{HanLee}; related invariant-fiber methods occur in symplectic moment formulas \cite{HolmKim} and determinant value counting \cite{KimOh}. These results concern other spaces and observables and do not themselves evaluate the critical finite-ensemble moment in Theorem~\ref{thm:introcomplete}.

A second methodological lineage concerns Gaussian geometry and stability. The relation between theta series and canonical slopes is surveyed by Bost \cite{Bost}; the reverse Minkowski theorem of Regev--Stephens-Davidowitz \cite{RSD} and the width-dependent stable Gaussian inequality of Letwin, Reis and Rothvoss \cite{LRR} supply deterministic control of Gaussian mass. The cyclotomic symmetry forces canonical filtration subspaces to be arithmetic submodules. In rank two this reduces instability to arithmetic lines. Our arithmetic input is a uniform estimate for the Euclidean projective height, a classical height appearing in arithmetic Rogers formulas \cite{Schanuel,GSV,GSVVshort}. For a line $W\subset K^2$, let $H(W)$ be the covolume of $W\cap\OO^2$ in its real span. We prove
\begin{equation}\label{eq:introheight}
 \sum_{W\in\mathbb P^1(K)\setminus\{[1:0],[0:1]\}} H(W)^{-z}
 \ll_z n\exp\left(-\frac{z\log 2-\log 3}{2}n\right),\qquad z>2.
\end{equation}
The height and fixed-field convergence range are classical. The contribution is explicit uniformity in the growing-degree tower, together with a critical truncated version used in the singular second-moment analysis. The same logarithmic unit separation supplies the determinant Fourier sampling estimate. Exact inverse-height identities link these deterministic estimates to the probability of rare codes. Recent work on slopes of Weyl modules \cite{AnthropicLattices} suggests extending these height estimates to flags, but those results are not used as proof inputs here.

The broader question motivating this work is which statistical properties of unstructured lattices persist for structured arithmetic ensembles, at what scales, and for which observables. Finite code averaging and Gaussian regularity are important in coding theory and lattice cryptography \cite{Loeliger,Campello,HuangNarayanan,LPR,LS,Youmans}. For cyclotomic regularity and smoothing methods see also Boudgoust--Lapiha \cite{BL}; for Gaussian mass and smoothing statistics of Haar-random real lattices see Pouly--Shen \cite{PoulyShen}. Their objectives and distributions differ from the critical arithmetic moment studied here. For example, the two-kernel theorem shows that Gaussian universality is possible at polylogarithmic moduli even where deterministic primal or dual vectors are much shorter than Haar-scale shortest vectors. This distinguishes Gaussian mass from sharp lattice-point counting, and typical geometry from rare-event statistics. Our critical result exhibits an exact failure of uniform integrability; it cannot be inferred solely from convergence in probability or equidistribution of bounded observables. These distinctions are important when interpreting the Gaussian heuristic or comparing random module ensembles. No computational hardness or cryptanalytic conclusion follows from the moment formulas alone. To the best of our knowledge, the combination of a complete critical rank-two moment, its two-code exceptional-mass classification, and the degree-uniform full-span asymptotic has not previously been established.

\subsection{Organization}
Sections~\ref{sec:prelim}--\ref{sec:consequences} develop the normalization, height estimates, positive mixtures, and two-kernel theorem, including the critical modulus and consequences for graph codes and shortest-vector scales. Section~\ref{sec:ranktwo} treats rank-two concentration and singular moments directly. Section~\ref{sec:determinant} evaluates the nonsingular Haar integral at arbitrary fixed rank; Section~\ref{sec:hecke} transfers it to the finite ensemble by explicit spectral estimates. Section~\ref{sec:complete} combines these results to classify the complete critical second moment and its exceptional configurations. Section~\ref{sec:future} sets out the remaining higher-rank conjecture.

\section{Lattice and arithmetic preliminaries}\label{sec:prelim}
Throughout, constants in $O(\cdot)$ and $\ll$ may depend on fixed $t,r$ and a fixed bound $C_*$ for $\abs{c}$, unless otherwise specified. All sums over embeddings in products of complex moduli use one representative from each conjugate pair. The determinant of a lattice in a proper subspace means its covolume in that subspace.

\subsection{Normalization, duality, and slopes}
The polynomial $X^n+1$ is the minimal polynomial of $\zeta=\zeta_{2n}$. The sum over odd powers of $\zeta$ gives $\Tr(\zeta^k)=0$ for $0<\abs k<n$ and $\Tr(1)=n$, proving orthonormality of the power basis. Thus $\OO^*=\OO$ and $\det I=N(I)$ for integral ideals $I$. The index in \eqref{eq:ensemble} is $q^{n(t-r)}$; multiplying by $a$ in dimension $N$ gives determinant one. Inclusion of $q\OO^t$ in $\Gamma_C$ and inclusion of $\Gamma_C$ in $\OO^t$ prove the stated kernel inclusions.

A full lattice is called stable if it has determinant one and every nonzero sublattice has determinant at least one. The following elementary observation will also apply to weighted ideal lattices.
\begin{lemma}[Irreducible symmetry and stability]\label{lem:stable}
Let a lattice in $K\otimes\RR$ be an $\OO$-module spanning $K$ over $\QQ$, with a Euclidean metric for which multiplication by $\zeta$ is an isometry. Its determinant-one normalization is stable. For a lattice $\mathcal A$ of module rank two in $K^2$ with the analogous isometry, set $b=(\det\mathcal A)^{1/(2n)}$. Either $b^{-1}\mathcal A$ is stable, or there is a unique maximal minimal-slope primitive sublattice $\mathcal A\cap W$ for a $K$-line $W$. In the latter case set
\[
 u=(\det(\mathcal A\cap W))^{1/n},\qquad
 v=(\det(\operatorname{proj}_{W^\perp}\mathcal A))^{1/n}.
\]
Then $u<v$, $uv=b^2$, and the two lattices in these definitions are stable after normalization by their respective scales.
\end{lemma}
\begin{proof}
Minimize $(\det B)^{1/\rank B}$ over primitive nonzero sublattices $B$, and among minimizers maximize rank. The minimum exists by discreteness of exterior-power lattices. For primitive sublattices $B_1,B_2$ the determinant inequality is
\[
 \det(B_1\cap B_2)\det\sat(B_1+B_2)\le \det B_1\det B_2,
\]
where the zero lattice has determinant one. To see this, project perpendicular to the common span and use the volume inequality for a concatenation of bases, then pass to saturation, which can only decrease covolume. The rank identity and minimality imply that the saturated sum of two minimizers is again a minimizer. The maximal-rank minimizer is therefore unique. Its rational span is invariant under all isometries preserving the lattice and in particular under $\zeta$. In module rank one, irreducibility forces the entire span, proving stability. In rank two, in the unstable case, the invariant proper rational span must be a $K$-line because $\QQ[\zeta]=K$. The quotient is a lattice because the intersection is primitive; its induced rotation is an isometry and is rationally irreducible, as is the rotation on the line. Determinant factorization gives $uv=b^2$ and the destabilizing inequality $u<b$ gives $u<v$.
\end{proof}

If $W$ is a rational lattice subspace, Poisson summation for shifted Gaussian sums shows
\begin{equation}\label{eq:filtration}
 Z_{\mathcal A}(s)\le Z_{\mathcal A\cap W}(s)
 Z_{\operatorname{proj}_{W^\perp}\mathcal A}(s).
\end{equation}
Indeed, summing first over each fiber of the orthogonal projection gives a shifted Gaussian sum in $\mathcal A\cap W$; it is at most the centered Gaussian sum since the Fourier coefficients of the periodized Gaussian are nonnegative. Also, in dimension $d$,
\begin{equation}\label{eq:poisson}
 Z_L(s)=\frac{s^d}{\det L}Z_{L^*}(1/s).
\end{equation}
The dual of a stable determinant-one lattice is stable: for a primitive sublattice in the dual, its determinant equals that of the complementary primitive sublattice of the primal lattice, by duality of the orthogonal quotient and determinant factorization. These facts apply equally to lattices in their real spans.

\subsection{A stable Gaussian estimate}
We use the following imported result, with its normalization made explicit.
\begin{theorem}[Letwin--Reis--Rothvoss, \cite{LRR}, Corollary 4.4, Eq.~(4.6)]\label{thm:lrr}
For a weakly stable lattice $M$ of dimension $d$ (all nonzero sublattices have determinant at least one),
\[
 Z_M(w)\le (1-e^{-1/(2e w^2)})^{-d},\qquad w>0.
\]
\end{theorem}
In particular, for determinant-one stable $M$ and $s$ in a fixed compact subset of $(0,\infty)$, constants $C_0,c_0>0$ give
\begin{align}
 1\le Z_{xM}(s)&\le \exp(C_0 d e^{-c_0 x^2}) &&(x\ge1),\label{eq:gauss-sparse}\\
 Z_{xM}(s)&\le e^{C_0d}\max\{1,(s/x)^d\} &&(x>0).\label{eq:gauss-all}
\end{align}
For the second bound one may in fact use an absolute constant $C_0$ for all $s>0$: apply the theorem if $s/x\le1$, otherwise apply \eqref{eq:poisson} and the theorem to $M^*$. Direct products of $t$ copies of normalized ideals satisfy these same estimates by multiplying the individual bounds.

\subsection{Residue-degree estimates}\label{subsec:residue}
For an odd prime $q$, all residue degrees equal $f=\operatorname{ord}_{2n}(q)$, so $g=n/f$ and $Q_i=q^f\equiv1\pmod{2n}$. In particular $Q_i\ge2n+1$. The group $(\ZZ/2n\ZZ)^\times$ is a two-group. If $f>1$, the lifting-the-exponent identity gives
\[
 v_2(q^f-1)=v_2(q-1)+v_2(q+1)+v_2(f)-1\le \log_2(q+1)+\log_2 f.
\]
Since $2n\mid q^f-1$, this proves $f\ge 2n/(q+1)$; the same bound for $f=1$ follows from $q\equiv1\pmod{2n}$. Define $E=f\log q$. Whenever $q\to\infty$ and $q\le\sqrt n$,
\begin{equation}\label{eq:residue}
 E/\log n\to\infty,\qquad n e^{-Aq^B}=o(E)\quad(A,B>0\text{ fixed}).
\end{equation}
For the second assertion divide by $E$ and use $(q+1)e^{-Aq^B}/(2\log q)\to0$. If instead $q>\sqrt n$, then $n e^{-Aq^B}=o(1)$. These elementary observations will be used to distinguish the two modulus regimes.

\section{A uniform Euclidean projective-height bound}\label{sec:height}
For $\alpha\in K^\times$, write $W_\alpha=K(1,\alpha)$, $M_\alpha=\OO^2\cap W_\alpha$, $h_\alpha=(\det M_\alpha)^{1/n}$. Set
\[
 I_\alpha=\OO\cap\alpha^{-1}\OO,\qquad
 \cH_z(K)=\sum_{\alpha\in K^\times}h_\alpha^{-zn}.
\]
The map $u\mapsto(u,\alpha u)$ identifies $M_\alpha$ with $I_\alpha$ equipped with a squared metric weight $1+\abs{\sigma(\alpha)}^2$ on each complex plane. Each such plane has real dimension two, so
\begin{equation}\label{eq:height}
 h_\alpha^n=N(I_\alpha)\prod_{\sigma}(1+\abs{\sigma(\alpha)}^2).
\end{equation}
The two coordinate lines have covolume one and are omitted from $\cH_z$.

\begin{theorem}[Height-zeta decay]\label{thm:height}
For every fixed real $z>2$ and $n=2^j\ge2$,
\begin{equation}\label{eq:heightbound}
 \cH_z(K_n)\le \frac{2nz}{z-2}\,\zeta_{K_n}(z/2)^2
 \left(\frac{3}{2^z}\right)^{n/2}.
\end{equation}
For each fixed $w>1$,
\begin{equation}\label{eq:zeta}
 \zeta_{K_n}(w)=\frac{1+O_w(n^{1-w})}{1-2^{-w}}.
\end{equation}
Consequently $\cH_z(K_n)\ll_z n e^{-\gamma_z n}$, where $\gamma_z=(z\log2-\log3)/2>0$.
\end{theorem}

\begin{lemma}[Unit separation]\label{lem:unit}
Put $m=n/2$, $\ell(u)=(\log\abs{\sigma(u)})_\sigma\in\RR^m$, and $\kappa=\operatorname{arsinh}(1/2)$. If two units $u,v$ do not differ by a root of unity, then $\norm{\ell(u)-\ell(v)}_1\ge m\kappa$.
\end{lemma}
\begin{proof}
Every unit in this tower is a root of unity times a real unit. For completeness, let $w$ be a unit. All conjugates of $w/\overline w$ have modulus one, so Kronecker's theorem gives $w/\overline w=\zeta^a$ for an integer $a$. At the unique prime $\mathfrak p=(1-\zeta)$ over two, conjugation acts trivially modulo $\mathfrak p^2$ since $\zeta-\zeta^{-1}\in\mathfrak p^2$. Hence $\zeta^a\equiv1\pmod{\mathfrak p^2}$. An odd power is not congruent to one, since $\zeta^a-1$ has valuation one for odd $a$. Thus $a$ is even, and $\zeta^{-a/2}w$ is real. This also gives a direct proof of the relevant Hasse unit-index property.

For a real unit $\epsilon\ne\pm1$, the nonzero algebraic integer $\epsilon-\epsilon^{-1}$ in $K^+$ has norm of modulus at least one. Set $y_\sigma=\abs{\log\abs{\sigma(\epsilon)}}>0$. Then $\abs{\sigma(\epsilon-\epsilon^{-1})}=2\sinh y_\sigma$. Concavity of $\log(2\sinh y)$ on $y>0$ implies
\[
 0\le m^{-1}\sum_\sigma\log(2\sinh y_\sigma)
 \le \log\left(2\sinh(m^{-1}\sum_\sigma y_\sigma)\right).
\]
Therefore $m^{-1}\sum y_\sigma\ge\kappa$. Apply this to the real-unit representative of $u/v$.
\end{proof}

\begin{proof}[Proof of Theorem~\ref{thm:height}]
Put $\mathfrak b=I_\alpha$ and $\mathfrak a=\alpha I_\alpha$; these are coprime integral ideals. For $x_\sigma=\log\abs{\sigma(\alpha)}$, the product formula and $1+e^{2x}=2e^x\cosh x$ imply
\begin{equation}\label{eq:cosh}
 h_\alpha^{-zn}=(N\mathfrak a\,N\mathfrak b)^{-z/2}
 \prod_{\sigma}(2\cosh x_\sigma)^{-z}.
\end{equation}
For fixed $\mathfrak a,\mathfrak b$ the possible generators of $\mathfrak a\mathfrak b^{-1}$ form an empty set or a single unit coset. Fix a nonempty coset $\alpha_0\OO^\times$ and let $A(\alpha)=m^{-1}\sum_\sigma\abs{x_\sigma}$. By Lemma~\ref{lem:unit} and disjoint $\ell^1$ balls of radius $m\kappa/2$ in $\RR^m$, the count with $A(\alpha)\le x$ is at most $2n(1+2x/\kappa)^m$. Here $2n$ is the order of the group of roots of unity, the kernel of the logarithmic map. Convexity and evenness of $\log\cosh$ give $\prod(2\cosh x_\sigma)^{-z}\le(2\cosh A(\alpha))^{-zm}$. Layer-cake integration, justified by nonnegativity, bounds the sum over the unit coset by
\[
 2nzm\int_0^\infty \tanh x\,(1+2x/\kappa)^m(2\cosh x)^{-zm}\,dx.
\]
Since $2/\kappa<4.5$ and $3(1+x^2)>1+4.5x$ for $x\ge0$, one has $1+2x/\kappa\le3\cosh^2x$. Using
\[
 \int_0^\infty\tanh x(2\cosh x)^{-b}\,dx=2^{-b}/b\qquad(b>0),
\]
the preceding bound is at most $\frac{2nz}{z-2}(3/2^z)^m$. Sum \eqref{eq:cosh} over ideal pairs, dropping the coprimality and principality restrictions, to obtain \eqref{eq:heightbound}.

For \eqref{eq:zeta}, the ramified factor is $(1-2^{-w})^{-1}$. The odd-prime factors satisfy $p^{f_p}\equiv1\pmod{2n}$, and different primes give distinct prime powers. Hence the logarithm of the remaining product is nonnegative and at most
\[
 C_w n\sum_{p\text{ odd}}p^{-f_pw}
 \le C_w n\sum_{l\ge1}(1+2nl)^{-w}=O_w(n^{1-w}).
\]
Exponentiating proves the assertion.
\end{proof}

\begin{remark}
For fixed $K$, convergence at $z>2$ is consistent with classical projective-height counting \cite{Schanuel}. The two coordinate points dominate the complete Euclidean projective-height zeta sum in the growing-degree limit. Roots of unity alone give the lower bound $2n\,2^{-zn/2}$ for $\cH_z(K_n)$; we do not claim the decay rate in \eqref{eq:heightbound} is optimal.
\end{remark}

\begin{corollary}[Continuous Gaussian statistics]\label{cor:continuous}
For fixed $t\ge3$, let $L$ be Haar-random on the principal continuous module-lattice space $\mathrm{SL}_t(K\otimes\RR)/\mathrm{SL}_t(\OO)$, with the metric \eqref{eq:metric}. For any $s>0$,
\[
 \EE Z_L(s)=1+s^N,\qquad \Var Z_L(s)=s^N\cH_t(K).
\]
In particular, at $s=e^{c/N}$ and bounded $c$ the variance is $O_t(ne^{-\gamma_t n})$.
\end{corollary}
\begin{proof}
Apply the arithmetic Siegel and Rogers formulas \cite[Theorem 4]{GSV} to the Gaussian and the product of two Gaussians, initially with nonnegative compactly supported approximations and then by monotone convergence. In the covolume-one normalization the independent-pair term equals $s^{2N}$, and the dependent nonzero pairs are indexed by $\alpha\in K^\times$ with weight $N(I_\alpha)^{-t}$. Their Gaussian integral in real dimension $N$ is
\[
 \int_{(K\otimes\RR)^t} e^{-\pi(\norm{x}^2+\norm{\alpha x}^2)/s^2}\,dx
 =s^N\prod_\sigma(1+\abs{\sigma(\alpha)}^2)^{-t}.
\]
Subtracting the square of the mean yields the stated variance by \eqref{eq:height}. Theorem~\ref{thm:height} supplies convergence and the uniform bound. The continuous formula is not needed for the finite-ensemble proof below.
\end{proof}

\section{Positive moment mixtures and duality}\label{sec:mixture}
For a fixed nonzero vector over $\FF_Q^t$, its incidence probability in a uniform $r$-dimensional subspace is $p_1=(Q^r-1)/(Q^t-1)$. For a fixed independent pair it is
\[
 p_2=\frac{(Q^r-1)(Q^r-Q)}{(Q^t-1)(Q^t-Q)}.
\]
These formulas follow by counting ordered independent vectors in a random subspace. We allow $p_2=0$ for $r=1$.

\subsection{First-moment identity}
For $S\subseteq[g]$, let $I_S=\prod_{i\in S}\mathfrak p_i$, $Q_S=N(I_S)$, $b_S=a Q_S^{1/n}$, and
\[
 w_S=\prod_{i\in S}(1-p_{1,i})\prod_{i\notin S}p_{1,i}.
\]
Each $w_S$ is a product probability; $\sum_S w_S=1$. In each residue field, the incidence probability of a vector $x$ is $p_{1,i}+(1-p_{1,i})\mathbf1_{x\in\mathfrak p_i^t}$. Multiplying and expanding proves
\begin{equation}\label{eq:firstmix}
 \EE_C Z_{L_C}(s)=\sum_S w_S Z_{aI_S^t}(s).
\end{equation}
By Lemma~\ref{lem:stable}, $Q_S^{-1/n}I_S$ is stable. The Poisson weights $\widetilde w_S=w_S b_S^{-N}$ are again a product probability, because
\begin{equation}\label{eq:localnorm}
 (1-p_{1,i})Q_i^{-r}+p_{1,i}Q_i^{t-r}=1.
\end{equation}
Under $\widetilde w$, the probability of including $i$ is $(1-p_{1,i})Q_i^{-r}$.

\subsection{Second-moment identity}
Fix an abstract two-dimensional space $U=\FF_Q^2$, identified with a subspace of $\FF_Q^t$. If $C$ is uniform of dimension $r$, define the constraint subspace $D=(C\cap U)^\perp$ with the ordinary bilinear pairing on $U$. For a specified subspace $D$ of dimension $j$,
\begin{equation}\label{eq:weightD}
 w_r(D)=\frac{\gq{t-2}{r-2+j} Q^{j(r-2+j)}}{\gq{t}{r}},
\end{equation}
where Gaussian binomial coefficients outside their valid ranges are zero. Indeed, after fixing the intersection $C\cap U$, choose the image of $C$ in the quotient by $U$ and then a lift given by a linear map into $U/(C\cap U)$. This counts all such subspaces. In particular, the probabilities for the zero subspace, a specified line, and the entire space are respectively
\begin{equation}\label{eq:ABC}
 A=p_2,\qquad B=p_1-p_2,\qquad C_0=1-(Q+1)p_1+Qp_2.
\end{equation}
They are nonnegative and $A+(Q+1)B+C_0=1$.

For any matrix $X\in\FF_Q^{t\times2}$ of rank $j'$, the probability that both its columns lie in a uniform code is
\begin{equation}\label{eq:incidence}
 \PP[\operatorname{im}X\subseteq C]=\sum_D w_r(D)\mathbf1_{XD=0}.
\end{equation}
For rank two the right side is $A$; for rank one it is $A+B$; and for rank zero it is one. This proves the identity, including for $r=1$.

For the CRT ensemble choose $D_i$ independently according to \eqref{eq:weightD} with $Q=Q_i$, and write $w_D=\prod_iw_r(D_i)$. Define the auxiliary lattice
\begin{equation}\label{eq:aux}
 \mathcal A_D=a\{z\in\OO^2:z\bmod\mathfrak p_i\in D_i^\perp\ \forall i\},\qquad
 b_D=a\left(\prod_iQ_i^{\dim D_i}\right)^{1/(2n)}.
\end{equation}
In the pair of original vectors, each of the $t$ coordinate rows is independently summed over this auxiliary lattice once the constraints are fixed. The Gaussian weight factors over rows. Equation \eqref{eq:incidence}, independence of local codes, and Tonelli's theorem yield the following identity.
\begin{proposition}[Positive second-moment mixture]\label{prop:mixture}
 For every $s>0$,
\begin{equation}\label{eq:secondmix}
 \EE_C Z_{L_C}(s)^2=\EE_w Z_{\mathcal A_D}(s)^t.
\end{equation}
 The determinant of $\mathcal A_D$ is $b_D^{2n}$. The Poisson weights $\widetilde w_D=w_Db_D^{-2N}$ sum to one, and under these weights the dual $\mathcal A_D^*$ has the auxiliary distribution for code rank $t-r$.
\end{proposition}
\begin{proof}
The determinant follows from the product of the local indices. For a subspace $D$ of dimension $j$, the Gaussian binomial symmetry in \eqref{eq:weightD} gives
\begin{equation}\label{eq:dualityweights}
 w_r(D)Q^{2(t-r)-tj}=w_{t-r}(D^\perp).
\end{equation}
For example, the denominator is unchanged on replacing $r$ by $t-r$, and the two upper Gaussian binomial indices in the numerators are complementary in $t-2$. The exponents on the two sides agree by expansion. Multiplying proves normalization. For lattice duality, the integral pairing \eqref{eq:metric} on $\OO$ is unimodular, hence nondegenerate modulo $q$. In the CRT decomposition it pairs a local factor with its conjugate factor through a nondegenerate finite-field trace pairing. Since each local code is linear over its residue field, its trace annihilator equals the ordinary bilinear orthogonal complement after conjugation: multiplying by arbitrary residue-field scalars tests the full field-valued pairing. Thus if $B_D=a^{-1}\mathcal A_D$, its dual is $q^{-1}$ times a lift of the conjugated complementary local codes. Multiplication by $a^{-1}q^{-1}=q^{-R}$ gives the auxiliary normalization for rate $1-R$. Conjugation merely permutes the factors and conjugates the subspaces, preserving the local laws. This proves the duality statement.
\end{proof}

For a single nonzero auxiliary row, the probability of satisfying the local constraints is $p_{1,i}$ by \eqref{eq:incidence}. In particular the same weights $w_S$ as in \eqref{eq:firstmix} give the exact one-row identity
\begin{equation}\label{eq:onerow}
 \EE_w Z_{\mathcal A_D}(s')=\sum_S w_S Z_{aI_S^2}(s'),\qquad s'>0.
\end{equation}

\subsection{Line intersections and volume tilting}
For a $K$-line $W\subset K^2$, let $M_W=W\cap\OO^2$, $h_W=(\det M_W)^{1/n}$, and $u_W(D)=(\det(\mathcal A_D\cap W))^{1/n}$. The module $M_W$ is saturated in $\OO^2$, so at each prime its localization is a rank-one direct summand (over a discrete valuation ring). In particular, its reduction has dimension one and its intersection with the prime-ideal kernel is $\mathfrak p_i M_W$. The local condition on $W$ thus either preserves all of $M_W$ or requires one additional prime factor. Hence
\[
 \mathcal A_D\cap W=a I_{S(D,W)}M_W,
 \qquad u_W(D)=a h_W N(I_{S(D,W)})^{1/n}.
\]
The determinant factor follows from $[M_W:I_SM_W]=N(I_S)$ for a rank-one projective module. For each local factor the unrestricted probability is $p_{1,i}$ by \eqref{eq:incidence}, and the restrictions are independent. The normalization \eqref{eq:localnorm} proves the exact identity
\begin{equation}\label{eq:linevolume}
 \EE_w u_W(D)^{-N}=h_W^{-N}.
\end{equation}

\section{Analysis of the auxiliary lattices}\label{sec:auxproof}
By Proposition~\ref{prop:mixture} and Poisson summation, it suffices to bound the auxiliary Gaussian mass in the half of the mixture where $b_D\ge1$. More precisely,
\begin{equation}\label{eq:split}
 \EE_C Z_{L_C}(s)^2=\EE_w[\mathbf1_{b_D\ge1}Z_{\mathcal A_D}(s)^t]
 +s^{2N}\EE_{\widetilde w}[\mathbf1_{b_D<1}Z_{\mathcal A_D^*}(1/s)^t].
\end{equation}
The dual half has overall scale $b_D^{-1}>1$ and complementary rate. In the estimates below, the same bounds apply to a strict or a weak lower cutoff at one, with one distinction at the balanced coordinate configuration, which we treat explicitly.

For $b_D\ge1$, take $u=v=b_D$ if the determinant normalization is stable; otherwise take the canonical line and slopes of Lemma~\ref{lem:stable}. In either case $uv=b_D^2\ge1$ and $u\le v$. The stable case is understood directly from \eqref{eq:gauss-sparse}--\eqref{eq:gauss-all} in dimension $2n$, rather than asserting a decomposition into two actual line lattices. The unstable case is governed by \eqref{eq:filtration} in dimensions $n,n$.

\subsection{Moderate slopes: a wider-Gaussian probability bound}
\begin{lemma}\label{lem:wide}
For fixed $t>2$ let $\chi=\min\{(t-2)(1-R),2R\}>0$, $\kappa'=\chi/4$ and $\kappa=\chi/8$. Then
\[
 \EE_w Z_{\mathcal A_D}(q^{\kappa'})\le e^{O(n)},\qquad
 \PP_w[b_D\ge1,\ u<q^\kappa]\le \exp(-\kappa n\log q+O(n)).
\]
\end{lemma}
\begin{proof}
Apply \eqref{eq:gauss-all} (with its width-independent constant) to the one-row identity \eqref{eq:onerow}:
\[
 \EE_w Z_{\mathcal A_D}(s')\le e^{O(n)}\left(1+(s')^{2n}\sum_Sw_Sb_S^{-2n}\right).
\]
Using $p_{1,i}\le Q_i^{-(t-r)}$ gives
\begin{align*}
 \sum_Sw_Sb_S^{-2n}&=q^{2(1-R)n}\prod_i\left[p_{1,i}+(1-p_{1,i})Q_i^{-2}\right]\\
 &\le 2^g q^{[2(1-R)-\min(t-r,2)]n}=2^g q^{-\chi n}.
\end{align*}
The first claim follows at $s'=q^{\chi/4}$. If the lattice is unstable with $u<q^\kappa$, the line Gaussian mass is at least $(q^{\kappa'}/u)^n\ge q^{\kappa n}$ by Poisson summation. In the stable case apply Poisson summation to the entire lattice to obtain $(q^{\kappa'}/b_D)^{2n}\ge q^{2\kappa n}$. Markov's inequality proves the second claim.
\end{proof}

Choose a small fixed $\eta\in(0,1)$, to be specified below. Divide the configurations with $b_D\ge1$ into three classes:
\[
 \mathrm{I}:u\ge q^\kappa,\qquad
 \mathrm{II}:\eta\le u<q^\kappa,\qquad
 \mathrm{III}:u<\eta.
\]
In Class II, both slopes are at least $\eta$, so the Gaussian bound and filtration give $Z_{\mathcal A_D}(s)^t\le e^{O_\eta(n)}$. Lemma~\ref{lem:wide} therefore shows that this class contributes $e^{-\Omega(n\log q)}$ to \eqref{eq:secondmix}, along $q\to\infty$.

\subsection{Very dense non-coordinate lines}
Class III must be unstable. Since $u<\eta$ and $uv\ge1$, the complementary slope satisfies $v>\eta^{-1}$. By Poisson summation on the line and \eqref{eq:gauss-sparse} on its normalized dual and on the quotient, we obtain
\begin{equation}\label{eq:densebound}
 Z_{\mathcal A_D}(s)^t\le (s/u)^N\exp(CN e^{-c_0/\eta^2}).
\end{equation}
The constants are independent of $\eta$ for $\eta$ sufficiently small. If the canonical line is non-coordinate, sum the bound over all possible lines, using positivity, \eqref{eq:linevolume}, and Theorem~\ref{thm:height}:
\begin{align*}
 &\EE_w[\mathbf1_{\mathrm{III},\ b_D\ge1,\ W\text{ non-coordinate}}Z_{\mathcal A_D}(s)^t]\\
 &\qquad\le s^N\exp(CN e^{-c_0/\eta^2})\sum_{W\text{ non-coordinate}}h_W^{-N}
 \ll_t n\exp(-\gamma_t n+Ctne^{-c_0/\eta^2}).
\end{align*}
Fix $\eta$ small enough that $Ct e^{-c_0/\eta^2}<\gamma_t/2$. This class contributes $O(n e^{-\gamma_t n/2})$. No summation over large-height Gaussian tails is required.

\subsection{Sparse auxiliary lattices and the kernel term}
Every auxiliary lattice contains $\mathcal K=q^R\OO^2$, whose Gaussian mass to the $t$-th power is $P_n(s)^2$. In Class I, the stable bound and filtration imply
\begin{equation}\label{eq:sparsebound}
 Z_{\mathcal A_D}(s)^t\le\exp(Cn e^{-c_0 q^{2\kappa}}).
\end{equation}
If $q>\sqrt n$, this is $1+o(1)$, which is at most $P_n(s)^2+o(1)$, so the Class I estimate follows immediately.

For $q\le\sqrt n$, a bound of $1+o(1)$ need not hold. Instead we estimate the Gaussian mass outside the common kernel in expectation. Write $z_S=n^{-1}\sum_{i\notin S}f_i$, so that $b_S=q^{R-z_S}$ and $w_S\le q^{-(t-r)nz_S}$. In \eqref{eq:onerow}, the full subset $S=[g]$ corresponds to $\mathcal K$. Dropping the negative kernel subtraction on other terms gives
\begin{equation}\label{eq:outside}
 0\le\EE_w[Z_{\mathcal A_D}(s)-Z_{\mathcal K}(s)]\le\sum_{S\ne[g]}w_SZ_{aI_S^2}(s).
\end{equation}
Fix $\delta\in(0,R)$. When $0<z_S<\delta$, the Gaussian term is at most $\exp(Cn e^{-c_0q^{2(R-\delta)}})=e^{o(E)}$ by \eqref{eq:residue}. The total probability of omitting any factor is at most $\sum_i p_{1,i}\le n q^{-(t-r)f}$. Thus these terms contribute $e^{-\Omega(E)}$. For $z_S\ge\delta$, use \eqref{eq:gauss-all} to bound each term by
\[
 e^{O(n)}q^{-n[(t-r)z_S-2(z_S-R)_+]}.
\]
Here $x_+=\max\{x,0\}$. The bracket is concave and piecewise linear, positive at both endpoints of $[\delta,1]$: its values there are $(t-r)\delta$ and $(t-2)(1-R)$. There are at most $2^n$ subsets, so this region contributes $e^{-\Omega(n\log q)}$. Hence \eqref{eq:outside} is $e^{-\Omega(E)}$.

For $X\ge Y\ge1$ we have $X^t-Y^t\le tX^{t-1}(X-Y)$. Apply this with $X=Z_{\mathcal A_D}(s)$ and $Y=Z_{\mathcal K}(s)$, using \eqref{eq:sparsebound} and \eqref{eq:residue}. Since the prefactor is $e^{o(E)}$, we obtain
\begin{equation}\label{eq:sparsecontrib}
 \EE_w[\mathbf1_{\mathrm{I},\ b_D\ge1}Z_{\mathcal A_D}(s)^t]
 \le P_n(s)^2+e^{-\Omega(E)}.
\end{equation}
Thus in either modulus regime the contribution is at most $P_n(s)^2+o(1)$.

\subsection{Very dense coordinate lines and the cross term}\label{subsec:coord}
For a coordinate line $W$, its height is one. Use the line tilt
\begin{equation}\label{eq:tilt}
 \widehat w_D=w_Du_W(D)^{-N},
\end{equation}
which is a product probability by \eqref{eq:linevolume}. For concreteness take $W=K(1,0)$. The local possibilities and their tilted weights are
\[
\begin{array}{lcll}
\toprule
 D_i&\widehat w_i(D_i)&\text{line restricted?}&\text{quotient restricted?}\\
\midrule
 0&A_iQ_i^{t-r}&\text{no}&\text{no}\\
 W^\perp&B_iQ_i^{t-r}&\text{no}&\text{yes}\\
 \text{other specified line}&B_iQ_i^{-r}&\text{yes}&\text{no}\\
 \FF_{Q_i}^2&C_{0,i}Q_i^{-r}&\text{yes}&\text{yes}\\
\bottomrule
\end{array}
\]
For the quotient column of the table, project onto the second coordinate. At a local constraint line different from $W^\perp$, its first-coordinate coefficient is nonzero, so any second coordinate lifts by solving for the first; simultaneous solvability at all factors follows by CRT. Thus the quotient is precisely a scaled ideal in the remaining coordinate. The line and quotient scales equal $a$ times the $n$-th roots of their respective ideal norms.

The distinguished choice is $D_i=W^\perp$ at every factor. From \eqref{eq:ABC} and the explicit $p_1,p_2$, with $m_0=\min\{r,t-r\}$,
\begin{equation}\label{eq:localdefect}
 1-B_iQ_i^{t-r}=O_t(Q_i^{-m_0}).
\end{equation}
For example $p_1 Q^{t-r}=(1-Q^{-r})/(1-Q^{-t})$ and $p_2/p_1=(Q^r-Q)/(Q^t-Q)$. In the distinguished configuration the lattice is exactly
\[
 q^{-(1-R)}\OO\oplus q^R\OO,\qquad b_D=q^{R-1/2}.
\]
Its Gaussian mass to the $t$-th power is exactly $s^Nq^{n(t-r)}P_n(s)D_n(s)$ by Poisson summation on the dense line. Its contribution under $w$ is therefore at most $s^NP_n(s)D_n(s)$ per coordinate line, since the corresponding tilted weight is at most one.

We must control all nondistinguished configurations that belong to Class III with this canonical coordinate line. Set
\[
 z_D=n^{-1}\sum_{i:D_i\ne W^\perp}f_i.
\]
For a fixed $\delta>0$, independence and \eqref{eq:localdefect} imply
\begin{equation}\label{eq:far}
 \PP_{\widehat w}(z_D\ge\delta)\le e^{-\Omega(n\log q)}.
\end{equation}
Indeed the probability of a specified defect subset is at most $C_t^g q^{-m_0\sum_{i\text{ defective}}f_i}$, and there are at most $2^n$ subsets. On this event, restrict to Class III and use \eqref{eq:densebound}: the Gaussian term relative to the line volume $(s/u_W)^N$ is at most $e^{O(n)}$. After tilting, the contribution is negligible.

On the near-distinguished region $z_D<\delta$, the table gives
\[
 u_W\le q^{-(1-R)+\delta},\qquad v_W\ge q^{R-\delta}.
\]
Choose $\delta<\min(R,1-R)$. By Poisson summation and the stable Gaussian bound, the correction factor to $(s/u_W)^N$ is at most
\begin{equation}\label{eq:nearcorr}
 \exp(Cn e^{-c_0 q^{2(\mu-\delta)}}),\qquad\mu=\min(R,1-R).
\end{equation}
If $q\le\sqrt n$, this is $e^{o(E)}$, while the probability of any defect is at most $O_t(n q^{-m_0 f})=e^{-\Omega(E)}$. All nondistinguished configurations therefore contribute $e^{-\Omega(E)}$. This bound is absolute, not relative to the possibly growing cross term. The distinguished configuration is assigned to the primal half if $R\ge1/2$, and otherwise to the dual half after exchanging $R$ and $1-R$.

If $q>\sqrt n$, the correction \eqref{eq:nearcorr} is uniformly $1+o(1)$; also $P_n,D_n=1+o(1)$. We need not require all local defects to disappear. When $R\ne1/2$, take $\delta<\abs{R-1/2}$ as well: since the exponent $\log_q b_D$ changes from $R-1/2$ by at most $z_D/2$, the near-distinguished region is entirely on the side dictated by the sign of $R-1/2$. Its contribution is at most $(1+o(1))s^N$ per coordinate line on the appropriate side. The opposite side is bounded using \eqref{eq:far}. When $R=1/2$, we have $r=t-r\ge2$ because $t\ge3$. The total tilted defect probability is at most $O_t(\sum_iQ_i^{-r})=O_t(n^{1-r})=o(1)$, using $Q_i\ge2n+1$. Thus nondistinguished terms contribute $o(1)$ even here. Assign $b_D=1$ only to the primal half in \eqref{eq:split}, so the balanced distinguished configuration is counted once, not twice.

There are two coordinate lines. We have proved, for the primal half with weak cutoff $b_D\ge1$, the bound
\begin{equation}\label{eq:coordcontrib}
 \EE_w[\mathbf1_{\mathrm{III},\ b_D\ge1,\ W\text{ coordinate}} Z_{\mathcal A_D}(s)^t]
 \le 2\mathbf1_{R\ge1/2}s^N P_n(s)D_n(s)+o(1).
\end{equation}
For the dual half use the strict cutoff $b_D^{-1}>1$, complementary rate and reciprocal width; its cross term appears only for $R<1/2$. For $q\le\sqrt n$ the error in each bound is $e^{-\Omega(E)}$.

\section{Completion of the concentration theorem}\label{sec:finish}
\subsection{Second moment}
Combining Classes I--III in both halves of \eqref{eq:split} gives
\begin{equation}\label{eq:secondupper}
 \EE_C Z_{L_C}(s)^2\le P_n(s)^2+2s^NP_n(s)D_n(s)+s^{2N}D_n(s)^2+o(1)
 =M_n(s)^2+o(1).
\end{equation}
If $q\le\sqrt n$, the preceding estimates give the stronger additive upper error $e^{-\Omega(\min\{n,E\})}$, absorbing the polynomial prefactor of the height estimate. The multiplier $s^{2N}=e^{2c}$ in the dual half is bounded uniformly. If $q>\sqrt n$, the error in \eqref{eq:secondupper} is still additive $o(1)$.

\subsection{First moment with absolute error}\label{subsec:firstproof}
For completeness we need a sufficiently strong matching lower (and upper) estimate on the first moment. Split \eqref{eq:firstmix} into $b_S\ge1$ and $b_S<1$, using the original probabilities on the first region and Poisson-transformed probabilities on the second. Let $z_S=n^{-1}\sum_{i\notin S}f_i$ as above. In the first region $b_S=q^{R-z_S}\ge1$. Choose fixed $\delta\in(0,\mu)$. For $z_S\ge\delta$, the original probability is at most $2^n q^{-(t-r)n\delta}=e^{-\Omega(n\log q)}$ in total. The Gaussian factor is at most $e^{O(N)}$ on this region, so the entire contribution is negligible. In the second region the dual scale is $b_S^{-1}\ge1$, and the transformed inclusion probabilities are at most $Q_i^{-r}$. The analogous region $1-z_S\ge\delta$ has negligible contribution after Poisson summation.

At the full subset $S=[g]$ the primal term is $w_{[g]}P_n(s)$; at the empty subset the Poisson term is $s^N\widetilde w_\varnothing D_n(s)$. In the small-modulus regime $q\le\sqrt n$, each endpoint weight differs from one by at most $n q^{-m_0 f}=e^{-\Omega(E)}$. The near-endpoint but non-endpoint subsets have the same probability bound and their Gaussian masses in the appropriate representation are at most $\exp(CN e^{-c_0 q^{2(\mu-\delta)}})=e^{o(E)}$. The endpoint masses themselves also satisfy this bound. Therefore
\begin{equation}\label{eq:firstsmall}
 \abs{\EE_C Z_{L_C}(s)-M_n(s)}\le e^{-\Omega(E)}\qquad(q\le\sqrt n).
\end{equation}
Moreover $\log M_n(s)=o(E)$ by \eqref{eq:residue}. Thus multiplying the absolute error by $M_n(s)$ still gives $e^{-\Omega(E)}$.

For $q>\sqrt n$, we instead treat the near-endpoint regions collectively: their appropriate probability measures give them mass $1-o(1)$ by the same tail bounds, and the stable Gaussian factors are uniformly $1+o(1)$. Since $P_n,D_n=1+o(1)$ in this regime, this proves
\begin{equation}\label{eq:firstlarge}
 \EE_C Z_{L_C}(s)=1+s^N+o(1)=M_n(s)+o(1)\qquad(q>\sqrt n).
\end{equation}
Here $M_n(s)$ is bounded. Neither argument assumes that the endpoint weights themselves converge to one for all splitting types.

\subsection{Mean-square conclusion}
By direct expansion,
\[
 \EE_C(Z_{L_C}(s)-M_n(s))^2=\EE_C Z_{L_C}(s)^2-M_n(s)^2
 -2M_n(s)(\EE_C Z_{L_C}(s)-M_n(s)).
\]
The first difference is at most the additive error in \eqref{eq:secondupper}, and the final term is $o(1)$ by \eqref{eq:firstsmall}--\eqref{eq:firstlarge}. Nonnegativity proves \eqref{eq:main}. In the small-modulus regime both errors are $e^{-\Omega(\min\{n,E\})}$, which proves \eqref{eq:rate} upon decreasing the constant in the exponent. Uniformity in bounded $c$ follows from the uniform Gaussian estimates and $s^N=e^c$. This completes the proof of Theorem~\ref{thm:main}.

\section{Consequences and limitations}\label{sec:consequences}
\subsection{The critical window}
\begin{proof}[Proof of Corollary~\ref{cor:critical}]
For $x\to\infty$, $\vartheta(x)=1+2e^{-\pi x^2}+O(e^{-4\pi x^2})$. Hence
\[
 \log\vartheta(x)^N=2N e^{-\pi x^2}(1+O(e^{-\pi x^2})).
\]
If $\pi q^{2\mu}-\log N\to x_0\in\RR$, multiplying $q^\mu$ by $s$ or $s^{-1}$ changes its squared value by $O(\log N/N)=o(1)$. The kernel with exponent $\mu$ thus tends to $F(x_0)=\exp(2e^{-x_0})$, and the other kernel tends to one unless the rate is balanced. The same reasoning applies for an offset tending to $-\infty$, yielding divergence. For offset tending to $+\infty$, the factors $s^{\pm2}=1+O(N^{-1})$ do not change the conclusion: if $\pi q^{2\mu}\le2\log N$ their change is $o(1)$, while otherwise the exponent exceeds $(3/2)\log N$ for sufficiently large $N$. Both kernel factors tend to one. If the offset does not tend to $+\infty$, there is a subsequence bounded above on which the kernel with exponent $\mu$ remains bounded away from one. Thus $M_n(s)$ cannot approach $1+e^c$. Equation \eqref{eq:main} proves all the asserted limits and equivalences.
\end{proof}
At a balanced rate, $q_{\mathrm{crit}}=\log N/\pi$. At the center of the window and $c=0$, the limiting mass is $2e^2$, rather than $2$. The formulas refer to sequences of admissible prime moduli with the specified limiting offset; no assertion about existence of every offset along every dimension sequence is needed.

\subsection{Systematic graph codes}
\begin{corollary}\label{cor:graph}
Theorem~\ref{thm:main}, including \eqref{eq:rate} with possibly a smaller constant, and Corollary~\ref{cor:critical} hold for the ensemble of graphs of uniform matrices in $(\OO/q\OO)^{(t-r)\times r}$, with the same normalization \eqref{eq:ensemble}.
\end{corollary}
\begin{proof}
A uniform local $r$-subspace is a graph over the first $r$ coordinates precisely when projection onto those coordinates is invertible. Its probability is
\[
 \frac{Q^{r(t-r)}}{\gq{t}{r}}=\prod_{j=1}^r\frac{1-Q^{-j}}{1-Q^{-(t-r+j)}}\ge1-O_t(Q^{-1}).
\]
For all sufficiently large $n$, the product of these probabilities over the factors is bounded below by a positive constant depending only on $t,r$, since $\sum_i Q_i^{-1}\le n/(2n+1)<1/2$. Conditional on all local subspaces being graphs, their matrices are independent uniform matrices over the residue fields; CRT identifies them with the asserted uniform matrix ensemble. The conditional expectation of the nonnegative squared error is at most its original expectation divided by the probability of this conditioning event. Apply Theorem~\ref{thm:main}.
\end{proof}

\subsection{Rank two and higher moments}
\begin{proposition}[Rank-two variance obstruction]\label{prop:ranktwo}
For $t=2,r=1$ and $q/\log N\to\infty$, with $c$ fixed, the mean Gaussian mass tends to $1+e^c$, but
\[
 \Var_C Z_{L_C}(e^{c/N})\ge (2-o(1))e^c\prod_i(1+Q_i^{-1})^{-1}.
\]
In particular the variance is bounded away from zero.
\end{proposition}
\begin{proof}
The proof of the first-moment approximation in Section~\ref{subsec:firstproof} does not require $t>2$; the stated growth of $q$ makes both kernel factors tend to one. At every factor choose the coordinate code spanned by the first coordinate. The probability of this simultaneous event is $\prod_i(Q_i+1)^{-1}=q^{-n}\prod_i(1+Q_i^{-1})^{-1}$. On this event the lattice is $q^{-1/2}\OO\oplus q^{1/2}\OO$, so its Gaussian mass is $(1+o(1))s^n q^{n/2}$. The centered square is consequently $(1+o(1))e^c q^n$, since the mean stays bounded. The second coordinate gives a disjoint event with the same contribution. Finally, $\prod_i(1+Q_i^{-1})^{-1}\ge\exp(-\sum_iQ_i^{-1})\ge e^{-1/2}$.
\end{proof}
The obstruction comes from rare codes and therefore does not rule out convergence in probability at rank two. More generally, fixing the same coordinate $r$-subspace at every prime gives probability $\prod_i {\genfrac{[}{]}{0pt}{}{t}{r}_{Q_i}}^{-1}$, where each Gaussian binomial is evaluated at the indicated field size. This probability is comparable, up to constants depending on $t,r$, to $q^{-nr(t-r)}$, using $\sum_i Q_i^{-1}<1/2$. In the regime $\pi q^{2\mu}-\log N\to+\infty$ the corresponding Gaussian mass is $(1+o(1))s^{nr}q^{nr(1-R)}$. Its contribution to a moment of order $\ell$ is therefore comparable to $q^{nr(1-R)(\ell-t)}$ for fixed $c$. This contribution persists at $\ell=t$ and diverges for $\ell>t$. We do not claim an asymptotic for higher moments below this order.

\subsection{Gaussian mass versus shortest vectors}
The deterministic inclusion $q^R\OO^t\subset L_C$ gives $\lambda_1(L_C)\le q^R$, and the dual inclusion gives $\lambda_1(L_C^*)\le q^{1-R}$. Thus if $q^{2\mu}=o(N)$, at least one of the primal and dual shortest vectors is $o(\sqrt N)$, regardless of the code. In particular, for balanced rates and $q\asymp (\log N)^{1+\epsilon}$ with $\epsilon>0$, Theorem~\ref{thm:main} gives $Z_{L_C}(1)\to2$ in mean square, while every such lattice has $\lambda_1(L_C)\le\sqrt q=o(\sqrt N)$. The natural volume-one ball radius is $(1+o(1))\sqrt{N/(2\pi e)}$. This establishes a separation between the Gaussian universality threshold and the necessary kernel scale for Haar-sized shortest vectors. It does not establish sufficiency of a polynomial modulus for shortest-vector universality.

\section{Critical rank: concentration and exceptional moments}\label{sec:ranktwo}
Throughout this section $t=2$, $r=1$, $N=2n$, and $s=e^{c/N}$. All asymptotics are uniform for bounded $c$. Write $P(s)=\vartheta(\sqrt q/s)^N$, $k_n=P(1)$, and $X_L(s)=Z_L(s)-1$. The first-moment argument in Section~\ref{subsec:firstproof} is valid at rank two independently of the second-moment proof. We use it to separate typical behavior from exceptional moments.

\subsection{First moments and duality}
\begin{lemma}[First-moment estimates]\label{lem:rankfirst}
For $q\to\infty$, $\EE Z_L(s)=P(s)+s^NP(1/s)+o(1)$. If $q\ge n^\epsilon$ for a fixed $\epsilon>0$, then for any $A,B>0$,
\[
 \EE Z_L(w)=1+w^N+O_{A,B,\epsilon}(n^{-A}),\qquad |N\log w|\le B\log n.
\]
If $q\ge n^{1+\epsilon}$, then on every compact interval $J\subset(0,\infty)$ the error in $\EE Z_L(w)=1+w^N+O(e^{-\omega(n)})$ is uniform in $w\in J$. Here $e^{-\omega(n)}$ denotes a quantity smaller than $e^{-Cn}$ for every fixed $C>0$ for sufficiently large $n$.
\end{lemma}
\begin{proof}
The first assertion is precisely Section~\ref{subsec:firstproof}. For the others use \eqref{eq:firstmix} with $b_S=q^{d_S/n-1/2}$, where $d_S=\sum_{i\in S}f_i$. Under $w_S$, omission of total degree at least $\delta n$ has probability at most $2^n q^{-\delta n}$; under $\widetilde w_S$, inclusion of that degree has the same bound. Here $0<\delta<1/2$ is fixed. In the region $b_S\ge1$ use the original measure; in the region $b_S<1$ apply Poisson and use the tilted measure. Away from the two endpoint regions the Gaussian factor in the appropriate representation is $e^{O_J(n)}$ by \eqref{eq:gauss-all}; the dual representation also has the factor $w^N$. In each endpoint region the scale in that representation is at least $q^{1/2-\delta}$, so the Gaussian factor differs from one by at most $\exp(Cn e^{-c_0q^{1-2\delta}})-1$. The endpoint probability masses differ from one by at most $2^nq^{-\delta n}$. In the logarithmic window $w^N$ is polynomially bounded and both errors are smaller than any inverse power of $n$. For fixed compact widths choose $\delta$ so that $(1+\epsilon)(1-2\delta)>1$; even multiplication by $w^N=e^{O_J(n)}$ preserves the stated superexponential error.
\end{proof}

\begin{lemma}[Isoduality]\label{lem:isodual}
For every code in the rank-two ensemble, $L^*=JL$ where $J(x_1,x_2)=(-\overline{x_2},\overline{x_1})$. In particular $Z_L(w)=w^N Z_L(1/w)$.
\end{lemma}
\begin{proof}
The determinant of two vectors in $\Gamma_C$ vanishes modulo each $\mathfrak p_i$, and hence belongs to $q\OO$. In the normalized lattice the determinant belongs to $\OO$. The pairing of $Jx$ and $y$ is the normalized trace of the conjugate of this determinant (up to sign), an integer because $\OO$ is self-dual in \eqref{eq:metric}. Thus $JL\subset L^*$; orthogonality of $J$ and equality of covolumes give equality. Apply \eqref{eq:poisson}.
\end{proof}

\begin{theorem}[Critical-rank concentration]\label{thm:rankoneconcentration}
For every $q\to\infty$,
\[
 \EE\left|\frac{Z_L(s)}{M_n(s)}-1\right|=o(1).
\]
If $q\ge n^\epsilon$, then $\EE|Z_L(s)-(1+e^c)|=O(N^{-1/2})$. The conclusions hold also for the systematic graph ensemble.
\end{theorem}
\begin{proof}
The theta expansion gives $P(e^{c/N})/k_n=1+o(1)$: differentiating $\log\vartheta(\sqrt x)$ for large $x$ bounds its derivative by $O(e^{-\pi x})$, so the logarithm of this ratio is $O_c(qe^{-\pi q/2})$. Hence $M_n(s)/k_n=1+e^c+o(1)$. Put $w(h)=(1-h/N)^{-1/2}$ and define
\[
 F_L(h)=\frac{Z_L(w(h))-P(w(h))}{k_n}
 =\int e^{h\rho}\,d\mu_L(\rho),
\]
where $\mu_L$ assigns weight $k_n^{-1}e^{-\pi\norm{x}^2}$ to $\rho=\pi\norm{x}^2/N$ for each $x\in L\setminus\sqrt q\OO^2$. By Lemma~\ref{lem:rankfirst}, $\EE F_L(h)=e^{h/2}+o(1)$ uniformly for bounded $h$. For $a_h=e^{h/2}$,
\[
 \EE\int(e^{h\rho}-a_h)^2\,d\mu_L
 =\EE(F_L(2h)-2a_hF_L(h)+a_h^2F_L(0))=o(1).
\]
Cauchy--Schwarz, first in the measure and then in the ensemble, yields $F_L(h)=a_h F_L(0)+o_{L^1}(1)$. Let $h\ne0$ be fixed and $h'=-h/(1-h/N)$, so $w(h')=1/w(h)$. Isoduality gives
\[
 P(w(h))/k_n+F_L(h)=w(h)^N(P(w(h'))/k_n+F_L(h')).
\]
Since $w(h)^N=a_h+O(N^{-1})$, it follows that $(a_h-1)(F_L(0)-1)=o_{L^1}(1)$. Applying the preceding estimate at $h=N(1-e^{-2c/N})$ proves the relative result.

For polynomial $q$, the kernels equal $1+O_A(n^{-A})$ in these windows. Lemma~\ref{lem:rankfirst} gives $\EE F_L(h)=e^{h/2}(1+h^2/(4N)+O_h(N^{-2}))+O_A(n^{-A})$. The expected squared integrand above is $O(N^{-1})$, so the Cauchy--Schwarz and duality steps yield $O(N^{-1/2})$ in absolute $L^1$. Conditioning on the graph event of probability $\prod_i Q_i/(Q_i+1)\ge e^{-1/2}$ transfers each nonnegative error estimate.
\end{proof}

\begin{corollary}\label{cor:rankwindow}
Put $x_n=\pi q-\log N$. At rank two, $Z_L(s)\to1+e^c$ in probability (and in $L^1$) if and only if $x_n\to+\infty$. If $x_n\to x\in\RR$, the $L^1$ limit is $(1+e^c)\exp(2e^{-x})$. If $x_n\to-\infty$, then $Z_L(s)$ diverges in probability with relative concentration as above. Under polynomial modulus growth, for $T_n\to\infty$, $T_n=o(\sqrt N)$,
\[
 \EE[(Z_L(s)-1-e^c)^2\mathbf1_{Z_L(s)\le T_n}]
 =O((1+T_n)/\sqrt N)=o(1).
\]
All assertions hold for graph codes as well.
\end{corollary}
\begin{proof}
Use $\log\vartheta(\sqrt q)=2e^{-\pi q}+O(e^{-2\pi q})$ and Theorem~\ref{thm:rankoneconcentration}. Necessity follows by taking a subsequence on which $x_n$ stays bounded above and then a further subsequence with a finite or negative-infinite limit. The truncated estimate follows by bounding the squared deviation by $(T_n+1+e^c)$ times its absolute value on the event indicated.
\end{proof}

\begin{remark}[A general first-moment principle]\label{rem:firstdual}
The same argument applies to any random determinant-one lattice $L$ of growing dimension $N$ if both $L$ and $L^*$ have first moments $1+e^c+o(1)$ uniformly for bounded $c$. Set $P=k_n=1$ and use $Z_L(1)=Z_{L^*}(1)$ in place of isoduality, applying the positive-measure argument to both ensembles. Then $Z_L(e^{c/N})\to1+e^c$ in $L^1$, without a second-moment hypothesis.
\end{remark}

\subsection{The critical height exponent and arithmetic stability}
\begin{theorem}[Truncated height-zeta estimate]\label{thm:criticalheight}
Let $\gamma_2=\tfrac12\log(4/3)$. Uniformly for $T\ge1$ with $\log T=o(n)$,
\[
 \sum_{\alpha\in K^\times:h_\alpha\le T} h_\alpha^{-2n}
 \le \exp\{-\gamma_2 n+O(\sqrt{n\log(eT)}+\log n)\}.
\]
\end{theorem}
\begin{proof}
The explicit inequality \eqref{eq:heightbound} holds for every $z>2$ with its displayed constants. For $0<\varepsilon\le1$, the Euler-product proof of \eqref{eq:zeta} gives $\log\zeta_K(1+\varepsilon/2)=O(1+\varepsilon^{-1})$ uniformly: the ramified factor is bounded and the remaining logarithm is at most $Cn(2n)^{-1-\varepsilon/2}\zeta(1+\varepsilon/2)$. Bound the truncated sum by $T^{\varepsilon n}\cH_{2+\varepsilon}(K)$ and apply \eqref{eq:heightbound}. Taking $\varepsilon=(n\log(eT))^{-1/2}$ gives the assertion.
\end{proof}

For a line $W$, let $u_W=(\det(L\cap W))^{1/n}$ and retain $h_W$ from Section~\ref{sec:height}. The volume identity \eqref{eq:linevolume} becomes $\EE u_W^{-2n}=h_W^{-2n}$. Also $u_W\ge q^{-1/2}h_W$. For distinct lines $W,W'$ we have $u_Wu_{W'}\ge1$, by determinant factorization for their full-rank sum and the volume inequality. Thus any line with slope strictly less than one is unique and is the destabilizing line of Lemma~\ref{lem:stable}.

\begin{corollary}[Arithmetic stability gap]\label{cor:stabilitygap}
Suppose $q\to\infty$ and $\log q=o(n)$. For fixed $1\le\lambda<(4/3)^{1/4}$,
\[
 \PP[\inf_W u_W\le\lambda]
 \le \exp[-(\gamma_2-2\log\lambda-o(1))n].
\]
In particular the probability of instability is exponentially small.
\end{corollary}
\begin{proof}
If $u_W\le\lambda$, then $h_W\le\lambda\sqrt q$. Markov's inequality and Theorem~\ref{thm:criticalheight} give the asserted bound for all non-coordinate lines together. For a coordinate line, write $d$ for the total residue degree where the local code does not preserve it. Its slope is $q^{-1/2+d/n}$. The degree of preserved factors must be at least $n/2-n\log\lambda/\log q$; their preservation probabilities are at most $Q_i^{-1}$. A union bound gives $2^g q^{-n/2}\lambda^n$ per coordinate line, negligible compared with the displayed estimate.
\end{proof}

\subsection{Deep instability and exceptional moments}\label{subsec:deep}
For a sufficiently small fixed $0<\eta<1$, let $\mathcal D_\eta=\{L:\inf_Wu_W<\eta\}$ and $\mathcal M_\eta=\mathcal D_\eta^c$. Set $A_n=\prod_i(1+Q_i^{-1})^{-1}$. The following theorem includes all coordinate configurations, not just the two codes constant across CRT factors.
\begin{theorem}[Deep-sector second moment]\label{thm:deep}
Suppose $q\ge n^\epsilon$ and $\log q=o(n)$. For sufficiently small fixed $\eta>0$,
\[
 \EE[(Z_L(s)-1-e^c)^2\mathbf1_{\mathcal D_\eta}]=2e^c+o(1),
 \qquad \PP(\mathcal D_\eta)\le(2+o(1))\eta^{2n}.
\]
The non-coordinate part of $\mathcal D_\eta$ contributes $e^{-\Omega(n)}$ to the uncentered second moment. For graph codes the centered second-moment expression is instead $e^c/A_n+o(1)$.
\end{theorem}
\begin{proof}
For a coordinate line $W$, a specified defect subset $S$ (the factors not preserving the line), with degree $d_S$, has probability $A_n q^{-n+d_S}$ and slope $u_W=q^{-1/2+d_S/n}$. Multiplying the probability by $u_W^{-2n}$ gives $A_nq^{-d_S}$. This defines a probability measure with independent defect probabilities $1/(Q_i+1)$. Under it the probability of $d_S\ge\delta n$ is at most $2^g q^{-\delta n}$ for any fixed $0<\delta<1/2$.

When $d_S\le\delta n$, the line has scale $u_W\le q^{-1/2+\delta}$ and its projected quotient has scale $u_W^{-1}$. By \eqref{eq:filtration}, \eqref{eq:poisson}, and \eqref{eq:gauss-sparse}, uniformly in this region,
\[
 Z_{L\cap W}(s)=(1+o(1))(s/u_W)^n,
 \qquad Z_L(s)=(1+o(1))(s/u_W)^n.
\]
Thus the second-moment contribution tends to $s^{2n}=e^c$ per coordinate line. For $u_W<\eta$ but $d_S>\delta n$, \eqref{eq:gauss-all} and the filtration bound give $Z_L(s)^2\le e^{O(n)}e^cu_W^{-2n}$, so the tilted degree tail bounds the remainder by $o(1)$.

For a non-coordinate destabilizing line $W$ with $u_W<\eta$, the same argument as in \eqref{eq:densebound} gives $Z_L(s)^2\le e^cu_W^{-2n}\exp(Cn e^{-c_0/\eta^2})$. Sum using the line-volume identity and restrict to $h_W\le\eta\sqrt q$. Theorem~\ref{thm:criticalheight} bounds the contribution by $\exp[-(\gamma_2-o(1)-Ce^{-c_0/\eta^2})n]$; choose $\eta$ small enough. The probability estimate follows by Markov and the same truncated height sum including both coordinate lines. Cauchy--Schwarz shows that centering changes the deep-sector moment by $o(1)$.

For graph codes condition on the absence of vertical local lines, an event of probability $A_n$. The vertical coordinate cannot destabilize. Under the horizontal coordinate tilt a specified forbidden vertical line has probability $1/(Q_i(Q_i+1))$, whose sum is $o(1)$ since $Q_i\ge2n+1$. The horizontal tilted mass of the conditioning event is therefore $1-o(1)$. All negligible terms remain negligible after conditioning, proving the formula.
\end{proof}

\begin{remark}
For a coordinate family the fraction of its limiting second-moment contribution at exactly $k$ defects, up to additive $o(1)$ for fixed $k$, is $A_n\binom gk Q^{-k}$, where $Q=q^f$. This follows from the tilted binomial law. If $g/Q\to\lambda$ the tilted count tends to $\operatorname{Poisson}(\lambda)$ and the defect-free fraction tends to $e^{-\lambda}$; necessarily $0\le\lambda\le1/2$. No existence assertion for particular modulus sequences is made.
\end{remark}

\begin{corollary}\label{cor:rankmomentlimits}
Under the hypotheses of Theorem~\ref{thm:deep}, $\liminf\Var Z_L(s)\ge2e^c$. For $1\le p<2$, $\EE[Z_L(s)^p\mathbf1_{\mathcal D_\eta}]=O_{p,c}(\eta^{(2-p)n})$. For every $p>2$, $\EE Z_L(s)^p\to\infty$ (also for graph codes).
\end{corollary}
\begin{proof}
The first assertion follows from the deep-sector limit and $\EE Z_L(s)=1+e^c+o(1)$. The second follows by H\"older and the probability estimate. For the third the all-horizontal code has probability $A_nq^{-n}$ (or $q^{-n}$ after graph conditioning), and mass $(1+o(1))s^nq^{n/2}$; its contribution diverges like a positive constant times $q^{(p/2-1)n}$.
\end{proof}

\subsection{Rank-stratified Gaussian moments}\label{subsec:rankstrata}
For each $K$-line define $A_W(L,w)=Z_{L\cap W}(w)-1$. Since every nonzero vector belongs to a unique line, put
\[
 X_L(w)=\sum_W A_W(L,w),\quad D_L(w)=\sum_W A_W(L,w)^2,
 \quad F_L^{\mathrm{ind}}(w)=\sum_{W\ne W'}A_W(L,w)A_{W'}(L,w).
\]
The last sum is ordered. Then exactly
\begin{equation}\label{eq:rankstrata}
 Z_L(w)^2=1+2X_L(w)+D_L(w)+F_L^{\mathrm{ind}}(w).
\end{equation}

\begin{proposition}[Line-mass dispersion]\label{prop:dispersion}
If $q\ge n^\epsilon$, then $\EE\sup_W A_W(L,s)=O(\log N/\sqrt N)$. Consequently $D_L(s)\to0$ and $F_L^{\mathrm{ind}}(s)\to e^{2c}$ in probability.
\end{proposition}
\begin{proof}
For a lattice $M$ of real dimension $d$, Poisson summation gives $Z_M(w')\le(w'/w)^d Z_M(w)$ when $w'\ge w$. Set $b=\log N$, $s'=se^{b/N}$, $h=N(1-e^{-2b/N})$ and $E(x)=\pi\norm{x}^2/s^2$. Define
\[
 R_L=\sum_{x\ne0}e^{-E(x)}|e^{hE(x)/N-b}-1|.
\]
Writing $G_L(z)=\sum_{x\ne0}e^{-E(x)}e^{zE(x)/N}$, two Cauchy--Schwarz inequalities bound $\EE R_L$ by
\[
 \{\EE G_L(0)\cdot\EE[e^{-2b}G_L(2h)-2e^{-b}G_L(h)+G_L(0)]\}^{1/2}.
\]
Lemma~\ref{lem:rankfirst} gives $\EE G_L(z)=s^N(1-z/N)^{-N/2}+O_A(N^{-A})$ at $z=0,h,2h$. Since $(1-h/N)^{-N/2}=e^b$ exactly and $e^{-2b}(1-2h/N)^{-N/2}=1+O(b^2/N)$, we get $\EE R_L=O(b/\sqrt N)$. Every line satisfies $|e^{-b}A_W(L,s')-A_W(L,s)|\le R_L$ and $1+A_W(L,s')\le e^{b/2}(1+A_W(L,s))$. Combining yields $A_W(L,s)\le e^{-b/2}+R_L/(1-e^{-b/2})$, uniformly in $W$. Finally $D_L\le(\sup_W A_W)X_L$, and $X_L\to e^c$ in probability by Theorem~\ref{thm:rankoneconcentration}.
\end{proof}

\begin{lemma}[Line-count tail]\label{lem:linetail}
If $q\ge n^{1+\epsilon}$, for every fixed $B>0$ and $3\le T\le e^{Bn}$,
\[
 \EE\#\{W:A_W(L,s)\ge T\}
 \le (32+o(1)) e^c e^{-\kappa n}(1+T)^{-2},
 \qquad \kappa=\log(5/4)-1/5>0.
\]
\end{lemma}
\begin{proof}
Differentiating Poisson summation for a $d$-dimensional lattice $M$ gives
\[
 \sum_x (\pi\norm{x}^2/w^2)e^{-\pi\norm{x}^2/w^2}\le(d/2) Z_M(w).
\]
If $d=n$ and $Z_M(w)\ge4$, the mean energy of its nonzero Gaussian is at most $2n/3$. At least one sixth of its nonzero mass lies at energies at most $4n/5$, and hence this low-energy mass is at least $1/2$.

Let $B_L(w)$ denote the nonzero Gaussian mass at energies $\pi\norm{x}^2/w^2\le4n/5$. For $h=1/4$,
\[
 \EE B_L(w)\le e^{hn(4/5)}\EE[Z_L(w/\sqrt{1+h})-1]
 \le (1+o(1))w^{2n} e^{-\kappa n},
\]
by Lemma~\ref{lem:rankfirst}, uniformly for compact positive widths. Take $w=s(4/(1+T))^{1/n}$, which stays in such a compact interval for the indicated range. The dimension-$n$ growth bound in the previous proof ensures $Z_{L\cap W}(w)\ge4$ for each line counted. Disjointness of the nonzero points on distinct lines gives the count at most $2B_L(w)$. Substitute $w^{2n}=16 e^c/(1+T)^2$.
\end{proof}

\begin{theorem}[Exact rank-one moment]\label{thm:rankstratified}
If $q\ge n^{1+\epsilon}$ and $\log q=o(n)$, then
\[
 \EE D_L(s)=2e^c+o(1),\qquad
 \EE\sum_{W\text{ non-coordinate}} A_W(L,s)^2=o(1).
\]
Moreover for each fixed $1<p<2$, $\EE\sum_W A_W(L,s)^p=o(1)$. For graph codes the first limit is replaced by $e^c/A_n+o(1)$, with the other conclusions unchanged.
\end{theorem}
\begin{proof}
On $\mathcal M_\eta$, all line slopes are at least $\eta$, so $A_W(L,s)\le e^{K_\eta n}$ by \eqref{eq:gauss-all} for a fixed constant $K_\eta$. The small-line contribution satisfies
\[
 \EE\sum_{A_W\le3}A_W^2\le e^c\EE\sup_W A_W+3\EE|X_L-e^c|=o(1).
\]
For larger masses integrate the counting tail of Lemma~\ref{lem:linetail}: the expectation on $\mathcal M_\eta$ is at most $9\EE\#\{W:A_W\ge3\}+2\int_3^{e^{K_\eta n}} T\EE\#\{W:A_W\ge T\}\,dT=O(ne^{-\kappa n})$. Thus $\EE[D_L\mathbf1_{\mathcal M_\eta}]=o(1)$.

On $\mathcal D_\eta$, $D_L\le Z_L^2$. Theorem~\ref{thm:deep} bounds the non-coordinate destabilizing sector by $o(1)$; on the coordinate sectors the dense coordinate line already accounts for the entire limiting second moment by the uniform approximations and tilted tail in its proof. This gives both assertions for order two. On $\mathcal M_\eta$, use $\sum_W A_W^p\le X_L^{2-p}D_L^{p-1}$ and H\"older. On $\mathcal D_\eta$ use $\sum_W A_W^p\le Z_L^p$ and Corollary~\ref{cor:rankmomentlimits}. The graph conditioning argument transfers the negligible quantities and Theorem~\ref{thm:deep} supplies the new coordinate limit.
\end{proof}

\begin{remark}[Transpose check]\label{rem:transpose}
For rank two, a pair of vectors is a $2\times2$ matrix with entries in $\OO$ before scaling. Its expected Gaussian weight is invariant under transposition because membership probabilities depend only on the local matrix ranks. If $a_n=\EE A_{K(1,0)}=\EE A_{K(0,1)}$, transposing matrices with exactly one zero column and both entries of the other column nonzero gives the exact identity
\[
 \EE[A_{K(1,0)}^2+A_{K(0,1)}^2]=2\EE X_L-4a_n.
\]
Under polynomial modulus growth $a_n=o(1)$: the line contribution on $d_S\ge(1-\delta)n$, $0<\delta<1/2$, is uniformly negligible by \eqref{eq:gauss-sparse}; on the remaining subsets use \eqref{eq:gauss-all} and the probability $A_n q^{-n+d_S}$ to bound the sum by $2^g e^{O(n)}\max(q^{-\delta n},q^{-n/2})$. This independently checks the coordinate second-moment constant even without the critical-height assumption.
\end{remark}

\subsection{A partial full fractional-moment result}
\begin{proposition}\label{prop:partialp}
Under the assumptions of Theorem~\ref{thm:rankstratified}, there exists $p_0>1$ such that $Z_L(s)\to1+e^c$ in $L^p$ for every fixed $1\le p<p_0$, also for graph codes.
\end{proposition}
\begin{proof}
By Lemma~\ref{lem:isodual}, $G(a)=\log Z_L(a^{-1/2})$ satisfies $G(a)=-(N/2)\log a+G(1/a)$; hence $G'(1)=-N/4$. Convexity gives $Z_L(w)\ge Z_L(1)e^{-N(w^{-2}-1)/4}$. Let $Y=Z_L(1)$ and $w_T=(1+(4/N)\log(T/2))^{-1/2}$. For $T\ge2$, $\PP(Y\ge T)\le\EE[Z_L(w_T)-1]$. Lemma~\ref{lem:rankfirst} gives, uniformly for $2\le T\le2e^{N/4}$, $\PP(Y\ge T)\ll T^{-2\log2}$, using concavity of $\log(1+4a)$ on $0\le a\le1/4$. Thus the truncated $p$-th powers are uniformly integrable for $p<2\log2$ (indeed use any intermediate exponent).

On $Y\ge2e^{N/4}$ the same deterministic inequality at $w=1/\sqrt2$ implies $Y\le2e^{N/4}(Z_L(1/\sqrt2)-1)$. The expected right-hand side is $O(e^{-\kappa' N})$ with $\kappa'=(\log2)/2-1/4>0$. On $\mathcal M_\eta$, Lemma~\ref{lem:stable}, \eqref{eq:filtration}, and \eqref{eq:gauss-all} give $Y\le e^{K N}$ for a fixed $K>0$. Thus the $p$-th moment on the large-mass region of $\mathcal M_\eta$ is $O(e^{((p-1)K-\kappa')N})$. The deep-sector $p$-th moment tends to zero for $p<2$ by Corollary~\ref{cor:rankmomentlimits}. Taking $p_0=\min(2\log2,1+\kappa'/K)$ proves uniform integrability and hence the $L^p$ limit at $c=0$. For bounded $c$ use $Z_L(s)\le e^{|c|}Y$ by monotonicity and isoduality, and the convergence in probability already proved. Conditioning transfers the claim.
\end{proof}

\section{The critical full-span moment: the determinant integral}\label{sec:determinant}
We now work at arbitrary fixed module rank $t\ge2$. Unlike the second-moment mixture of Section~\ref{sec:mixture}, the method here treats only tuples of full arithmetic rank. Write $m=n/2$, $K_{\RR}=K\otimes_{\QQ}\RR$, and
\[
 G_{n,t}=\mathrm{SL}_t(K_{\RR})=\mathrm{SL}_t(\mathbb C)^m,
 \qquad \Gamma_{n,t}=\mathrm{SL}_t(\OO),\qquad
 \mathcal X_{n,t}=G_{n,t}/\Gamma_{n,t}.
\]
Use Haar probability $\mu_{n,t}$ on this quotient. The lattice associated to $g\Gamma_{n,t}$ is $g\OO^t$ in the normalized metric \eqref{eq:metric}. For $L=g\OO^t$, independence of columns means independence of their preimages in $K^t$; equivalently their matrix is nonsingular at each archimedean embedding. Set
\begin{equation}\label{eq:fullobservable}
 F_t(L,s)=\sum_{\substack{X\in M_t(\OO)\\\det X\ne0}}
       e^{-\pi\norm{gX}_F^2/s^2}.
\end{equation}
The squared Frobenius norm is the sum of the squared norms of the $t$ columns. The same definition applies to the finite ensemble by using the arithmetic rank of the integral matrix before scalar normalization. At $t=2$ it is exactly $F_L^{\mathrm{ind}}$ of \eqref{eq:rankstrata}.

\subsection{Unfolding at critical rank}
For the next result let $g_{n,t,s}(z)$ be the probability density, with respect to the covolume-one Lebesgue measure $dz$ on $K_{\RR}$, of the determinant of a continuous $t\times t$ matrix with independent entries of density $s^{-n}e^{-\pi\norm{x}^2/s^2}$. Define
\[
 \mathcal Z_{K,t}=\prod_{j=2}^t\zeta_K(j),\qquad
 b_t(\delta)=\sum_{\mathfrak a_1\cdots\mathfrak a_{t-1}\mid(\delta)}
                   \prod_{j=1}^{t-1}(N\mathfrak a_j)^{-j}.
\]
Here and below divisors are nonzero integral ideals, including the unit ideal; divisibility means that the product ideal divides the principal ideal $(\delta)$.
\begin{theorem}[Critical determinant-fiber formula]\label{thm:haarexact}
For every $s>0$,
\begin{equation}\label{eq:haarexact}
 \int_{\mathcal X_{n,t}}F_t(L,s)\,d\mu_{n,t}(L)
 =\frac{s^{t^2n}}{\mathcal Z_{K,t}}
       \sum_{0\ne\delta\in\OO}g_{n,t,s}(\delta)b_t(\delta).
\end{equation}
\end{theorem}
\begin{proof}
For a fixed $0\ne\delta\in\OO$, the left $\Gamma_{n,t}$-orbits of integral matrices of determinant $\delta$ are in bijection with full row submodules of $\OO^t$ having determinant ideal $(\delta)$. Such a module is free by the Steinitz classification, since its determinant ideal is principal. A basis may be adjusted by a unit to have determinant exactly $\delta$, and two such bases differ by an element of $\Gamma_{n,t}$. Each matrix stabilizer is trivial. The number $r_{K,t}(\delta)$ of these modules is the product of the local counts. At a prime of norm $Q$, triangular normal form gives the generating series $\prod_{j=0}^{t-1}(1-Q^jz)^{-1}$ for submodules of determinant valuation $d\ge0$: fixing diagonal valuations $d_1+\cdots+d_t=d$ gives a product of $Q^{j d_i}$ with exponents $j=0,\ldots,t-1$. Dividing each coefficient by $Q^{(t-1)d}$ and multiplying over primes gives
\[
 r_{K,t}(\delta)/|N_{K/\QQ}(\delta)|^{t-1}=b_t(\delta).
\]
In the additive metric \eqref{eq:metric}, the local complex measure is $(2/n)\,d\Re z\,d\Im z$. Disintegrate the product matrix measure $dX$ by $d\delta$ along the determinant map, writing $d\nu_1$ for the induced measure on $G_{n,t}$ at determinant one. In a chart with nonzero cofactor, the measure is $(2/n)^{t^2-1}$ times the squared modulus of the invariant algebraic differential form obtained by dividing the remaining coordinate differential by that cofactor. The global factor $n^{-(t^2-1)n/2}$ is $|D_K|^{-(t^2-1)/2}$, so this is the archimedean Tamagawa normalization. The finite-place volume of $\mathrm{SL}_t(\OO_{\mathfrak p})$ is $\prod_{j=2}^t(1-Q^{-j})$ by counting the group over the residue field and lifting. Strong approximation and the Tamagawa number one theorem for $\mathrm{SL}_t$ \cite{Weil,PR} therefore give
\[
 \nu_1(G_{n,t}/\Gamma_{n,t})=\mathcal Z_{K,t}.
\]
For a matrix $X_0$ of determinant $\delta$, right multiplication by $X_0$ has Jacobian $|N(\delta)|^t$ in the full matrix space and $|N(\delta)|$ on the determinant coordinate. Its fiber Jacobian is $|N(\delta)|^{t-1}$. Hence
\[
 \int_{G_{n,t}}e^{-\pi\norm{gX_0}_F^2/s^2}\,d\nu_1(g)
 =s^{t^2n}g_{n,t,s}(\delta)|N(\delta)|^{-(t-1)}.
\]
Unfold the orbits by Tonelli's theorem and divide by the covolume $\mathcal Z_{K,t}$ to obtain \eqref{eq:haarexact}. The finiteness of the sum also follows from the bounds below (or the cusp estimate in Lemma~\ref{lem:fullsup}).
\end{proof}
This identity differs from the independent-column Rogers formula below critical rank: a square nonsingular matrix has a determinant invariant and the group is no longer transitive on all nonsingular matrices. The arithmetic factor in \eqref{eq:haarexact} retains that invariant, including the ramified prime.

\subsection{The Gaussian determinant distribution}
Use the Fourier pairing $\exp(2\pi i\langle\xi,z\rangle)$ of \eqref{eq:metric}. The complex components of the random matrix are independent; at each embedding its entries have density $(a_s/\pi)e^{-a_s|z|^2}$, with $a_s=2\pi/(ns^2)$. Condition on its first $t-1$ columns. Their squared exterior volume has the distribution $a_s^{-(t-1)}\prod_{j=2}^t G_j$, where the independent gamma variables $G_j$ have shape $j$ and rate one. This follows by successively projecting each isotropic complex Gaussian column onto the orthogonal complement of its predecessors: the squared norm of a projection to complex dimension $j$ is gamma of shape $j$, times $a_s^{-1}$, and its conditional distribution is independent of the previous columns. The last column makes the determinant a complex Gaussian of conditional variance $a_s^{-t}\prod_{j=2}^t G_j$. Thus the single-embedding characteristic function is
\begin{equation}\label{eq:gammachar}
 \phi_{n,t,s}(u)=\EE\exp\left(-\left(\frac{n}{2\pi}\right)^{t-2}s^{2t}|u|^2\prod_{j=2}^t G_j\right),
 \qquad \widehat g_{n,t,s}(\xi)=\prod_\sigma\phi_{n,t,s}(\sigma(\xi)).
\end{equation}
Indeed the complex Fourier pairing uses the factor $2/n$ in the inner product; the characteristic function of a circular complex Gaussian of variance $v$ contributes $\exp[-(2\pi/n)^2v|u|^2]$. At $t=2$ this gives exactly
\begin{equation}\label{eq:ranktwochar}
 \widehat g_{n,2,s}(\xi)=\prod_\sigma(1+s^4|\sigma(\xi)|^2)^{-2}.
\end{equation}
For $t\ge3$, integrate $G_2$ in \eqref{eq:gammachar} and write
\[
 \Lambda=\left(\frac n{2\pi}\right)^{t-2}s^{2t}\prod_{j=3}^t G_j,
 \qquad \phi_{n,t,s}(u)=\EE(1+\Lambda|u|^2)^{-2}.
\]
For $s$ near one, $\EE\Lambda^{-2}=O_t(n^{-2(t-2)})$ because $\EE G_j^{-2}=1/((j-1)(j-2))$. The elementary inequality $(1+\lambda v)^{-2}\le(1+\lambda^{-2})(1+v)^{-2}$ gives
\begin{equation}\label{eq:kernelcompare}
 0\le\widehat g_{n,t,s}(\xi)\le(1+O_t(n^{-1}))\prod_\sigma(1+|\sigma(\xi)|^2)^{-2},\qquad t\ge3.
\end{equation}
For $t=2$ and $s=e^{c/(tn)}$, the same upper bound with a factor $e^{O(|c|)}$ follows from \eqref{eq:ranktwochar}. All these bounds are uniform in $\xi$ and in bounded $c$.

The same conditioning calculation yields the density at zero:
\begin{equation}\label{eq:detzero}
 g_{n,t,s}(0)=\left(\frac{(2\pi/n)^{t-1}s^{-2t}}{(t-1)!}\right)^{n/2}.
\end{equation}
Here the density of a complex Gaussian of variance $v$ at zero is $1/(\pi v)$ in ordinary complex Lebesgue measure, and the covolume-one convention multiplies this by $n/2$. To record a uniform tail bound, put
\[
 R_t(z)=\frac2n\sum_\sigma |\sigma(z)|^{2/t}.
\]
The gamma integral for the conditional density at one embedding has integrand proportional to
\[
 \left(\prod_{j=2}^t u_j^{j-2}\right)
 \exp\left(-\sum_{j=2}^t u_j-\frac{a_s^t|z|^2}{\prod_{j=2}^t u_j}\right).
\]
Reserve half the first sum for integrability, and apply AM--GM to the remaining $t$ positive terms to obtain $\exp(-b_t'a_s|z|^{2/t})$ with $b_t'>0$. The ratio of the remaining gamma integrals to their values at zero is a constant depending only on $t$. Multiplying over the embeddings gives, for a fixed positive $b$ and $s$ near one,
\begin{equation}\label{eq:dettail}
 g_{n,t,s}(z)\le e^{O_t(n)}g_{n,t,s}(0)e^{-bR_t(z)}.
\end{equation}
In particular this density is continuous (by dominated convergence in the conditional density) and its periodization on any ideal is absolutely and locally uniformly convergent.

\subsection{Uniform sampling of determinant densities}
\begin{lemma}[Arithmetic Fourier summability]\label{lem:detfourier}
For each fixed $D_0>0$ and bounded $c$, uniformly over integral ideals $\mathfrak a$ of norm $D\le n^{D_0 n}$, and $s=e^{c/(tn)}$,
\begin{equation}\label{eq:detfourier}
 \sum_{0\ne\xi\in\mathfrak a^*}\widehat g_{n,t,s}(\xi)
 \le D\exp[-(\gamma_{\mathrm u}-o(1))n],\qquad
 \gamma_{\mathrm u}=\tfrac12\log(8/(3\sqrt3)).
\end{equation}
Here $\mathfrak a^*=\overline{\mathfrak a}^{-1}$ denotes its Euclidean dual.
\end{lemma}
\begin{proof}
By \eqref{eq:ranktwochar}--\eqref{eq:kernelcompare} it suffices to sum $K_2(\xi)=\prod_\sigma(1+|\sigma(\xi)|^2)^{-2}$. Put
\[
 C(\xi)=\prod_\sigma2\cosh(\log|\sigma(\xi)|).
\]
As in Section~\ref{sec:height}, the ideal $\mathfrak b=(\xi)\overline{\mathfrak a}$ is integral and satisfies $|N(\xi)|=N\mathfrak b/D$. Thus
\[
 K_2(\xi)=\frac D{N\mathfrak b} C(\xi)^{-2}
 \le\left(\frac D{N\mathfrak b}\right)^{1+\varepsilon/2} C(\xi)^{-2+\varepsilon},
\]
where the inequality follows from $C(\xi)\ge |N(\xi)|^{1/2}$. For each fixed $\mathfrak b$, the possible nonzero $\xi$ lie in a single unit coset if any exist. By Lemma~\ref{lem:unit}, the count with mean absolute logarithmic magnitude at most $x$ is bounded by $2n(1+2x/\kappa)^m$ with $\kappa=\operatorname{arsinh}(1/2)$. Convexity gives $C(\xi)\ge(2\cosh x)^m$ at mean absolute logarithmic magnitude $x$.

We need summability at an exponent slightly below two, so we use a different majorant from the proof of Theorem~\ref{thm:height}. For $x\ge0$, $1+2x/\kappa\le2e^x$: the minimum of the difference occurs at $x=\log(1/\kappa)$ and is positive since $2(1+\log\kappa)>\kappa$. For $p>1$ near two and $0<\tau<p-1$, set
\[
 G(p-\tau)=\sup_{x\ge0}\frac{2e^x}{(2\cosh x)^{p-\tau}}.
\]
Layer-cake integration on one unit coset and the integral evaluated in Section~\ref{sec:height} give
\[
 \sum_{\xi\text{ in coset}}C(\xi)^{-p}
 \le 2npm\,G(p-\tau)^m\int_0^\infty\tanh x(2\cosh x)^{-\tau m}dx
 =\frac{2np}{\tau}G(p-\tau)^m2^{-\tau m}.
\]
Since $G(2)=3\sqrt3/8<1$ (maximize at $\tanh x=1/2$) and $G$ is continuous near two, taking $p=2-\varepsilon$ and $\tau=\varepsilon$ with $\varepsilon=(n\log(en))^{-1/2}$ gives the exponential saving $\exp[-(\gamma_{\mathrm u}-o(1))n]$. Summing over $\mathfrak b$ bounds the full kernel sum by
\[
 D^{1+\varepsilon/2}\zeta_K(1+\varepsilon/2)\exp[-(\gamma_{\mathrm u}-o(1))n].
\]
By the Euler-product estimate in the proof of Theorem~\ref{thm:criticalheight}, $\log\zeta_K(1+\varepsilon/2)=O(1+\varepsilon^{-1})=o(n)$; also $\varepsilon\log D=o(n)$ in the stipulated range. This proves \eqref{eq:detfourier}.
\end{proof}

\begin{theorem}[Full-span Haar asymptotic]\label{thm:haarfull}
For every fixed $t\ge2$ and $s=e^{c/(tn)}$,
\begin{equation}\label{eq:haarfull}
 \int_{\mathcal X_{n,t}}F_t(L,s)\,d\mu_{n,t}(L)=e^{tc}+O_t(e^{-\gamma n})
\end{equation}
for some $\gamma>0$, uniformly for $c$ in compact intervals.
\end{theorem}
\begin{proof}
Periodize the determinant density on $\mathfrak a$, use Fourier coefficients on the torus and evaluate at zero. Local uniform convergence follows from \eqref{eq:dettail}, and absolute Fourier convergence from Lemma~\ref{lem:detfourier}; hence Poisson summation yields
\[
 \sum_{\delta\in\mathfrak a}g_{n,t,s}(\delta)=D^{-1}+O(e^{-(\gamma_{\mathrm u}-o(1))n})
\]
uniformly for $D\le n^{D_0n}$. Put $X_n=n^{D_0n}$ with fixed $D_0>t$ and restrict the product of the divisor ideals in \eqref{eq:haarexact} to norm at most $X_n$. We have $R_t(\delta)\ge |N(\delta)|^{2/(tn)}$ by AM--GM. Each cyclotomic coefficient of an element with $R_t(\delta)\le T$ is at most $(mT)^{t/2}$ in absolute value by the inverse Fourier formula in the power basis. Thus the number of such elements is at most $(1+2(mT)^{t/2})^n$. Also $b_t(\delta)\le |N(\delta)|^{t-1}$: the number of ordered ideal divisor choices is at most the number of divisors to the power $t-1$, and $\prod_{\mathfrak p\mid(\delta)}(1+v_{\mathfrak p}(\delta))\le |N(\delta)|$. Consequently \eqref{eq:dettail} bounds the total omitted determinant weight by $\exp[-\Omega_t(n^{2D_0/t})+O_t(n\log n)]$, by summing successive dyadic ranges of $R_t$. The same bound applies to the omission from the divisor cutoff, since a product ideal of norm exceeding $X_n$ can divide only such determinants.

Reverse the remaining divisor sum in \eqref{eq:haarexact} and apply Poisson to $\mathfrak a=\mathfrak a_1\cdots\mathfrak a_{t-1}$. Subtraction of $g_{n,t,s}(0)$ costs $\exp[-(t-1)n\log n/2+O_t(n)]$ times the sum of the truncated weights. That sum is $e^{o(n)}$: the variable with exponent one is bounded by $X_n^{\varepsilon}\zeta_K(1+\varepsilon)$ with $\varepsilon=(n\log(en))^{-1/2}$, and the other variables have exponents at least two. The Poisson errors are thus exponentially small. The principal term, extended to all products, is
\[
 \sum_{\mathfrak a_1,\ldots,\mathfrak a_{t-1}}\prod_{j=1}^{t-1}(N\mathfrak a_j)^{-j-1}
 =\mathcal Z_{K,t};
\]
the extension costs at most $X_n^{-1/2}\prod_{j=1}^{t-1}\zeta_K(j+1/2)$, by extracting a half power of the product norm. The zeta factors are uniformly bounded by \eqref{eq:zeta}. Divide by $\mathcal Z_{K,t}$ and note that $s^{t^2n}=e^{tc}$.
\end{proof}

\section{Hecke transfer of the full-span moment}\label{sec:hecke}
The nonsingular statistic is the part of the critical moment that can be transferred by spectral averaging without an arithmetic cusp truncation. We give explicit costs in the degree, since a fixed-field effective equidistribution theorem with unspecified constants would not suffice.
\subsection{A bounded observable on the entire quotient}
\begin{lemma}[Uniform cusp suppression]\label{lem:fullsup}
For fixed $t\ge2$, uniformly for $s$ in a compact positive interval,
\begin{equation}\label{eq:fullsup}
 \sup_{L\in\mathcal X_{n,t}}F_t(L,s)\le\exp\left(\frac{t(t-1)}2n\log n+O_t(n)\right).
\end{equation}
\end{lemma}
\begin{proof}
Use the canonical filtration of a Euclidean lattice, with normalized stable successive quotients (see \cite{Bost,LRR,RSD}). Its uniqueness implies that multiplication by $\zeta_{2n}$ preserves it, since this action is an isometry on every $g\OO^t$. Thus the filtration is by arithmetic submodules, of quotient ranks $d_i$ and nondecreasing covolume scales $\lambda_i$ (covolume to the power $1/(nd_i)$), with $\sum_i d_i=t$ and $\prod_i\lambda_i^{d_i}=1$. Put $S=\max_i\lambda_i\ge1$. Iterating the shifted Gaussian inequality \eqref{eq:filtration} and applying the stable bounds of Section~\ref{sec:prelim} gives
\[
 Z_L(s)\le e^{O_t(n)}\prod_{\lambda_i<1}\lambda_i^{-nd_i}\le e^{O_t(n)}S^{(t-1)n}.
\]
In the stable case $S=1$, this already proves the claim. Otherwise let $M$ be the last proper filtration sublattice and $P$ its orthogonally projected quotient. A full-rank tuple has a vector outside $M$, and the Gaussian mass of such vectors is at most $Z_M(s)(Z_P(s)-1)$. The normalized quotient has scale $S$, hence the stable bound gives $Z_P(s)-1\le e^{O_t(n)}e^{-bS^2}$ for an absolute $b>0$ depending only on the width interval. Using $Z_M\le Z_L$, we obtain
\[
 F_t(L,s)\le t Z_L(s)^t (Z_P(s)-1)\le e^{O_t(n)} S^{t(t-1)n}e^{-bS^2}.
\]
Maximize over $S\ge1$ (substitute $u=S^2$) to get \eqref{eq:fullsup}.
\end{proof}
This gives $\|F_t\|_2\le(\|F_t\|_\infty\int F_t)^{1/2}$, so Theorem~\ref{thm:haarfull} gives
\begin{equation}\label{eq:fullL2}
 \|F_t(\cdot,s)\|_2\le\exp\left(\frac{t(t-1)}4n\log n+O_t(n)\right)
\end{equation}
in the critical window. The estimate controls the actual observable, not a truncation of it.

\subsection{The finite correspondence and its spectral norm}
Let $T_{q,r}$ denote normalized averaging over the double coset of
\[
 a_{q,r}=q^{-(1-r/t)}\operatorname{diag}(I_r,qI_{t-r})\in G_{n,t}.
\]
This element commensurates $\Gamma_{n,t}$, since conjugation is by the indicated integral diagonal matrix. The degree is $\prod_i {\genfrac{[}{]}{0pt}{}{t}{r}}_{Q_i}$. Indeed reduction of $\mathrm{SL}_t(\OO)$ modulo $q\OO$ is onto by generation of each local group by elementary matrices, so the orbit is exactly the set of submodules in \eqref{eq:ensemble}. The determinant ideal of each integral module is $(q)^{t-r}$, so the module is free and a basis of determinant $q^{t-r}$ can be chosen. After the scalar normalization it belongs to the special-linear component. Consequently
\begin{equation}\label{eq:heckeensemble}
 (T_{q,r}F)(\OO^t)=\EE_C F(L_C).
\end{equation}
The correspondence commutes with the left real group action, preserves Haar probability, and has adjoint $T_{q,t-r}$, since the inverse of $a_{q,r}$ is conjugate to $a_{q,t-r}$ by an integral determinant-one signed permutation.

\begin{lemma}[Degree-uniform spectral contraction]\label{lem:heckegap}
On mean-zero $L^2(\mathcal X_{n,t})$ one has
\begin{equation}\label{eq:heckegap}
 \|T_{q,r}\|\le2^g q^{-\delta_t n},\qquad
 \delta_t=\begin{cases}25/64,&t=2,\\1/2,&t\ge3,\end{cases}
\end{equation}
where $g$ is the number of primes over $q$.
\end{lemma}
\begin{proof}
We use the composed correspondence $T_{q,r}^*T_{q,r}$, in which the archimedean scalar normalizations multiply to $q^{-1}$. At a prime of norm $Q$ a pair of complementary steps is a chain of local submodules between $\varpi^2\OO_{\mathfrak p}^t$ and $\OO_{\mathfrak p}^t$ of total index $Q^t$. The resulting normalized elementary-divisor exponents are in $\{-1,0,1\}$ and sum to zero. The return to the identity occurs exactly when the intermediate chain ends at $\varpi\OO_{\mathfrak p}^t$, and has probability $(\gq{t}{r})^{-1}$, at most $Q^{-r(t-r)}$. For every nonidentity Cartan type there is both a $+1$ and a $-1$ exponent. Thus there is a root with absolute valuation difference two. The determinant-one composition corresponds by strong approximation to a product of spherical operators of $\mathrm{SL}_t(K_{\mathfrak p})$: the normalized global matrices now have determinant one over $K$, the local submodule chains have independent choices, and the local compact double cosets are exactly their elementary-divisor types. This avoids having to pass to a projective group or mix determinant classes.

For $t\ge3$ use Oh's uniform matrix-coefficient theorem \cite[Theorem 1.1]{Oh}. On the mean-zero adelic automorphic space there are no nonzero vectors invariant by an entire local special-linear factor. In fact a vector with that invariance, after averaging at the other finite compact subgroups, corresponds by strong approximation to a function invariant under the dense subgroup $\mathrm{SL}_t(\OO[1/\mathfrak p])$ in the archimedean group (here $\OO[1/\mathfrak p]$ means elements integral away from $\mathfrak p$). This forces a constant. Equivalently this argument works on the closed representation generated by the finite-compact-fixed space under the local factor; invariants at the other finite compacts persist. The local group is generated by its split unipotent subgroups. For spherical unit vectors, choose the singleton strongly orthogonal root just identified. Oh's bound is the rank-one Harish--Chandra function $Q^{-\ell/2}(1+\ell(Q-1)/(Q+1))$ at root difference $\ell$. At $\ell=2$ this is at most $3/Q$. The local norm of the composition is therefore at most $Q^{-r(t-r)}+3/Q\le4/Q$.

For $t=2$ the composition is exactly $(Q+1)^{-1}I+Q(Q+1)^{-1}H_2$, where $H_2$ is normalized averaging on the distance-two sphere in the $(Q+1)$-regular local tree. The local spectral bound toward Ramanujan is $\vartheta=7/64$ for cuspidal $\mathrm{GL}_2$ over any number field \cite{BB}. The cuspidal $\mathrm{SL}_2$ representations lift as constituents of restrictions of cuspidal $\mathrm{GL}_2$ representations by \cite[Theorem 5.2.2]{LabesseSchwermer}. If such a constituent has a local special-linear compact-fixed vector, an appropriate local determinant-character twist makes the lift spherical: the action of $\mathrm{GL}_2(\OO_{\mathfrak p})$ on that fixed space factors through the compact abelian determinant group. Twisting by a unitary character changes neither the bound nor the determinant-one operator. The normalized distance-one eigenvalue has absolute value at most $2Q^{-1/2+\vartheta}$ by the Satake formula $Q^{1/2}(\alpha+\beta)/(Q+1)$, and the distance-two tree relation shows that the composition has eigenvalue of modulus at most $4Q^{-1+2\vartheta}$. This relation is independent of the unitary determinant twist. The continuous spectrum of the split rank-one group has unitary inducing parameters, so the same estimate holds there with $\vartheta=0$; the residual spectrum consists of constants, from the pole of the trivial inducing character. These are excluded on the mean-zero subspace. Thus the bound on the local composition is $4Q^{-2\delta_2}$.

The local components commute and $\prod_iQ_i=q^n$. Multiplication of their operator norm bounds followed by a square root gives \eqref{eq:heckegap}. This is the ideal-norm-scale estimate used in Hecke equidistribution \cite{COU,dBPTW}, with its dependence on the number of residue factors made explicit.
\end{proof}

\subsection{Local averaging at the exact starting lattice}
\begin{theorem}[Critical full-span theorem]\label{thm:fullspan}
Let $t\ge2$, $1\le r<t$ be fixed and $q\asymp n^A$ be odd primes. Define
\[
 A_t=\begin{cases}176/25,&t=2,\\(4t^2-t-3)/2,&t\ge3.\end{cases}
\]
If $A>A_t$, then for $s=e^{c/(tn)}$,
\begin{equation}\label{eq:fullspan}
 \EE_C F_t(L_C,s)=e^{tc}+o(1),
\end{equation}
uniformly for bounded $c$. There is no restriction on splitting of $q$.
\end{theorem}
\begin{proof}
Take a product of coordinate neighborhoods $U_n$ of the identity in $G_{n,t}$ with radius $r_n=1/(n\log(en))$ in each of the $t^2-1$ complex coordinates per embedding. Use a determinant-one chart with cofactor near one. The group elements and inverses have operator norms at most $e^{\eta_n}$ for $\eta_n=O_t(r_n)$, uniformly at the embeddings. The map to the arithmetic quotient is injective: if $u_2^{-1}u_1\in\Gamma_{n,t}$ then all embeddings of each entry of its difference from the identity have modulus less than one, so the algebraic norm forces the difference to vanish. The Haar normalization in Theorem~\ref{thm:haarexact} gives
\[
 \mu_{n,t}(U_n)\ge e^{-O_t(n)}n^{-(t^2-1)n/2}r_n^{(t^2-1)n},
\]
where the uniformly bounded zeta factors have been absorbed. For the normalized averaging density $h_n=\mathbf 1_{U_n}/\mu_{n,t}(U_n)$ this means
\[
 \|h_n\|_2\le\exp\left((\tfrac34(t^2-1)+o(1))n\log n\right).
\]
Since $u\in U_n$ preserves arithmetic independence and changes lengths by at most factors $e^{\pm\eta_n}$,
\[
 F_t(uL,se^{-\eta_n})\le F_t(L,s)\le F_t(uL,se^{\eta_n}).
\]
Average over the exact Hecke orbit, then over $u$; commutation with the left action bounds $(T_{q,r}F_t(\cdot,s))(\OO^t)$ between $\langle h_n,T_{q,r}F_t(\cdot,se^{\pm\eta_n})\rangle$. Cauchy--Schwarz, \eqref{eq:fullL2}, and Lemma~\ref{lem:heckegap} show that either of these local averages differs from its Haar mean by at most
\begin{equation}\label{eq:transfererror}
 \exp\left[\left(\frac{4t^2-t-3}{4}+o(1)\right)n\log n-\delta_t n\log q\right].
\end{equation}
The factor $2^g$ is absorbed in the $o(1)$ coefficient because $g\le n$. This tends to zero when $A\delta_t>(4t^2-t-3)/4$, exactly the condition in the theorem. As $tn\eta_n=o(1)$, the Haar means at $se^{\pm\eta_n}$ both tend to $e^{tc}$ by Theorem~\ref{thm:haarfull}. Finally apply \eqref{eq:heckeensemble}.
\end{proof}
The proof uses no assertion of a new automorphic spectral gap: it combines known local matrix-coefficient bounds with degree-explicit estimates for the particular Gaussian observable. The stated thresholds are sufficient rather than sharp. For example, in rank two localizing only in the noncompact directions using maximal compact symmetry can reduce the localization cost; we retain the full-dimensional argument here.

\section{The complete critical second moment}\label{sec:complete}
\begin{theorem}[Critical rank two and exceptional codes]\label{thm:complete}
Let $t=2,r=1$, $q\asymp n^A$ with $A>176/25$, and $s=e^{c/(2n)}$. Then
\begin{equation}\label{eq:complete}
 \EE Z_L(s)\to1+e^c,\qquad
 \EE Z_L(s)^2\to1+4e^c+e^{2c},\qquad
 \Var Z_L(s)\to2e^c.
\end{equation}
Let $\mathcal E_i$ be the code that selects the $i$th coordinate line at every prime above $q$, for $i=1,2$, and put $\mathcal E=\mathcal E_1\cup\mathcal E_2$. The entire limiting centered second moment is carried by these two configurations:
\begin{equation}\label{eq:exhaust}
 \EE[(Z_L(s)-1-e^c)^2\mathbf1_{\mathcal E_i}]\to e^c\quad(i=1,2),\qquad
 \EE[(Z_L(s)-1-e^c)^2\mathbf1_{\mathcal E^c}]\to0.
\end{equation}
In particular $\PP(\mathcal E)\sim 2q^{-n}$ and $Z_L(s)\xrightarrow{L^p}1+e^c$ for every fixed $1\le p<2$. These conclusions are uniform for bounded $c$.
\end{theorem}
\begin{proof}
Lemma~\ref{lem:rankfirst} gives the mean and Theorem~\ref{thm:rankstratified} gives $\EE D_L(s)=2e^c+o(1)$. The rank-stratified identity \eqref{eq:rankstrata} and Theorem~\ref{thm:fullspan} give \eqref{eq:complete}. Each $\mathcal E_i$ has probability $\prod_j(Q_j+1)^{-1}\sim q^{-n}$, because $\sum_j Q_j^{-1}\le n/q=o(1)$. The corresponding orthogonal lattice $q^{-1/2}\OO\oplus q^{1/2}\OO$ has mass $(1+o(1))s^n q^{n/2}$ by the one-dimensional theta product and Poisson summation; its centered square is $(1+o(1))e^cq^n$. Thus each event contributes $e^c+o(1)$. Their sum equals the limiting centered second moment in \eqref{eq:complete}; nonnegativity proves the complement estimate. The $L^p$ conclusion follows from convergence in probability and bounded second moments, by uniform integrability of the $p$th powers. Alternatively split into the complement, where the centered $L^2$ error vanishes, and the two events, where the $p$th moment contribution is $O(q^{-(1-p/2)n})$.
\end{proof}
At width one the limits are respectively $2$, $6$, and $2$. The exceptional mass is not a nonsingular correlation: the ordered tuple ranks zero, one and two contribute respectively $1$, $4e^c$, and $e^{2c}$. Of the rank-one contribution, $2e^c$ comes from tuples with exactly one nonzero column and $2e^c$ from tuples in coordinate lines. Their overlap is negligible (the single-entry first moments vanish, by the transpose check in Remark~\ref{rem:transpose}).

\begin{corollary}[Effect of conditioning]\label{cor:conditioned}
Under Theorem~\ref{thm:complete}, the systematic graph ensemble over the first coordinate has limiting second moment $1+3e^c+e^{2c}$ and limiting variance $e^c$. If the multiplier is further conditioned to be invertible modulo $q\OO$, then $Z_L(s)\to1+e^c$ in $L^2$ and its second moment tends to $(1+e^c)^2$.
\end{corollary}
\begin{proof}
The graph event is of probability $\prod_i Q_i/(Q_i+1)\to1$ and contains exactly one of the two exceptional codes. The invertible graph event is of probability $\prod_i(Q_i-1)/(Q_i+1)\to1$ and contains neither. Divide the estimates \eqref{eq:exhaust} by these probabilities and use convergence of the conditional first moments (which follows from the unconditioned $L^1$ estimate). The same reasoning applies to the ensemble conditioned only on $\mathcal E^c$.
\end{proof}

\begin{proposition}[Noncommutation of limits]\label{prop:fixedfield}
Fix the field $K=K_n$ and rank two, and fix $s>0$. As odd prime moduli $q\to\infty$ with $n$ fixed,
\[
 \EE_C Z_L(s)^2\longrightarrow\infty.
\]
In contrast, Theorem~\ref{thm:complete} gives a finite limit in the simultaneous growing-degree polynomial-modulus regime.
\end{proposition}
\begin{proof}
For a fixed $K$-line $W\subset K^2$ let $M_W=\OO^2\cap W$ and $h_W=(\det M_W)^{1/n}$. Its reduction is one-dimensional at every prime because $M_W$ is saturated. With probability $\prod_i(Q_i+1)^{-1}\sim q^{-n}$ all local codes preserve this line; on the event $L\cap W=q^{-1/2}M_W$. At fixed $n$, Poisson summation gives $A_W(L,s)=Z_{L\cap W}(s)-1\sim s^n q^{n/2}h_W^{-n}$. Thus $\liminf_{q\to\infty}\EE A_W^2\ge s^{2n}h_W^{-2n}$. For any finite collection of lines, their squared masses are a nonnegative part of $Z_L(s)^2$ by \eqref{eq:rankstrata}. Schanuel's fixed-field projective height asymptotic \cite{Schanuel} implies $\sum_W h_W^{-2n}=\infty$, since the Euclidean height is comparable to the usual absolute projective height at fixed $K$ and the counting exponent is $2n$. Let the finite collection increase. The Haar critical second moment also diverges. For non-coordinate row lines $K(1,\alpha)$, apply the independent-vector adelic Rogers formula \cite{KimRogers,AlamStrombergsson} with one independent vector, retaining the integrality condition $I_\alpha=\OO\cap\alpha^{-1}\OO$. The Gaussian integral is $s^{2n}\prod_\sigma(1+|\sigma(\alpha)|^2)^{-2}$ with coefficient $N(I_\alpha)^{-2}$, precisely $s^{2n}h_\alpha^{-2n}$ by \eqref{eq:height}. The formula uses only one independent column, so it applies at ambient rank two. Summing the same divergent height series proves divergence by monotone convergence. The finite critical limit in \eqref{eq:complete} is therefore not the limit of ordinary fixed-field full-moment equidistribution.
\end{proof}

\section{Further directions}\label{sec:future}
\subsection{The remaining critical-order conjecture}
For arbitrary fixed $t,r$, denote by $\mathcal M_k(s)$ the expected Gaussian weight of ordered $t$-tuples of arithmetic rank exactly $k$. Thus $\mathcal M_0=1$ and $\mathcal M_t=\EE F_t$. Theorem~\ref{thm:fullspan} settles the full-rank term for sufficiently large fixed polynomial $A$, and Theorem~\ref{thm:complete} gives the entire decomposition at $t=2$. We propose the following extension in a simultaneous polynomial-modulus regime.
\begin{conjecture}[Critical rank decomposition]\label{conj:critical}
For each fixed $t\ge3$ and $1\le r<t$, there exists $A_0(t,r)$ such that for $q\asymp n^A$ with fixed $A>A_0(t,r)$ and $s=e^{c/(tn)}$,
\[
 \mathcal M_k(s)\longrightarrow
 \begin{cases}
 1,&k=0,\\ 2\binom tk e^{kc},&1\le k<t,\\ e^{tc},&k=t.
 \end{cases}
\]
In particular the conjectured critical moment is
\[
 \EE Z_L(s)^t\longrightarrow 2(1+e^c)^t-1-e^{tc}.
\]
\end{conjecture}
The first family of proper-rank terms corresponds to coordinate row spaces (exactly $k$ nonzero independent columns). The second is suggested by coordinate column spaces: at critical order the expected square-matrix measure is invariant under transposition, since the Gaussian weight and the code-containment probability both depend symmetrically on the matrix and its local ranks. Establishing their asymptotic contributions, negligible overlap, and suppression of matrices with neither coordinate row nor column space requires additional work; we make no unconditional claim about all the proper-rank terms for $t\ge3$.

The obstacle is more than the absence of a spectral estimate. A full-rank tuple must enter the sparsest canonical quotient, providing the cusp suppression in Lemma~\ref{lem:fullsup}. An intermediate-rank tuple can remain within a dense block and a nearly neutral block, avoiding the sparse quotient entirely. For example a rank-three slope profile of the form $q^{-b},1,q^b$ permits rank-two tuples in the first two directions. Tilting by the determinant of the dense block does not automatically control the Gaussian correction from the neutral block. At critical order the available line-height estimates cannot be applied to arbitrary nested submodules; one needs a uniform estimate for Grassmannian heights and, in deep cusps, a weighted flag-height estimate or corresponding tilted quotient regularity. The direct rank-one partition of the nonzero vectors used in Section~\ref{sec:ranktwo} has no analogue for the masses of all arithmetic planes. We do not include earlier exploratory higher-rank Grassmannian estimates as proven lemmas in this paper.

The positive mixture generalizes algebraically to moment order $1\le\ell\le t$: replace the two-dimensional test space $U$ by $\FF_Q^\ell$ and assign to a specified constraint subspace of dimension $j$ the weight
\[
 \frac{\gq{t-\ell}{r-\ell+j}Q^{j(r-\ell+j)}}{\gq{t}{r}},
\]
with the out-of-range binomial terms zero. The local annihilation probability is the probability that the random code contains the corresponding column space, as follows by taking the orthogonal complement of its intersection with $U$. Thus the $\ell$th moment is a positive average of Gaussian masses of auxiliary rank-$\ell$ modules raised to the $t$th power. It is natural to ask whether Gaussian moment universality holds throughout $\ell<t$ in the above-threshold regime. Extending the elementary mixture proof would require several slopes and dimension-uniform Grassmannian height sums; extending the spectral argument would require integrability or cusp truncations adapted to each arithmetic rank. The recent slope results for Weyl modules \cite{AnthropicLattices} suggest studying these questions through exterior powers and highest-weight representations. Slope inequalities alone are not counting theorems.

\subsection{Modulus thresholds and other observables}
The sufficient polynomial exponent in Theorem~\ref{thm:fullspan} comes from the localization volume and the coarse uniform bound on $F_t$, and is not meant to be optimal. One can try to reduce these costs by exploiting maximal compact symmetry, or by estimating the $L^2$ norm of the nonsingular statistic more directly. Reaching the logarithmic critical-modulus window for the complete second moment is a separate question; the exceptional-code mechanism there need not be described by exactly the same asymptotic probabilities. The fixed-degree divergence in Proposition~\ref{prop:fixedfield} also suggests a phase diagram for larger moduli where the truncated critical height sum ceases to be dominated by coordinate lines.

Other problems include the distribution of shortest vectors outside the deterministic kernel, higher or mixed Gaussian widths, shifted Gaussian sums, and ensembles induced by actual key-generation procedures. Our Gaussian theorem does not imply sharp ball-counting asymptotics: the radial mass of the Gaussian at width one is concentrated near $\sqrt{N/(2\pi)}$, rather than the volume-one ball radius. It also does not provide an efficient algorithm for evaluating the Gaussian mass of an individual lattice, nor a computational security guarantee. The broader program is to determine the observables for which arithmetic structure persists, the scales at which it disappears, and the extent to which rare arithmetic configurations dominate moments without affecting typical behavior.

\section*{Acknowledgments and AI assistance}
This work was conducted with substantial assistance from OpenAI's ChatGPT, including mathematical exploration, development of proof arguments, literature research, and preparation of the manuscript. The author takes responsibility for the mathematical content and conclusions of the paper.

\end{document}